\documentclass[a4paper, english, 10pt]{amsart}

\usepackage{amsthm,amssymb,url,hyperref}
\usepackage{fullpage}
\usepackage{stmaryrd}
\usepackage[all]{xy}
\usepackage{color}
\usepackage[all]{xy}
\usepackage{tikz}
\usepackage{enumitem}
\usepackage{amsmath}

\theoremstyle{plain}
\newtheorem{theorem}{Theorem}[section]

\newtheorem{conjecture}[theorem]{Conjecture}

\newtheorem{corollary}[theorem]{Corollary}

\newtheorem{lemma}[theorem]{Lemma}

\newtheorem{proposition}[theorem]{Proposition}

\theoremstyle{definition}

\newtheorem{example}[theorem]{Example}
\newtheorem{remark}[theorem]{Remark}

\newtheorem*{introtheorem}{Theorem}
\newtheorem*{introprop}{Proposition}
\newtheorem*{introcor}{Corollary}
\newtheorem*{introconj}{Conjecture}

\def\!#1{!#1}

\def\ker#1{\mathrm{ker}(#1)}

\def\aut#1{\mathrm{Aut}(#1)}

\def\aff#1{\mathrm{Aff}#1}

\def\con#1{\mathrm{Con}#1}
\def\lmlt{\mathrm{LMlt}}
\def\dis{\mathrm{Dis}}
\def\rad{\mathrm{rad}}

\def\fix{\mathrm{Fix}}
\def\sym{\mathrm{Sym}}

\def\S{\mathcal{S}}

\DeclareMathOperator{\lcm}{lcm}
\DeclareMathOperator{\sg}{Sg}

\def\comment#1{{\color{red} #1}}
\def\fs#1{{\color{cyan} #1}}

\def\setof#1#2{\{#1\, : \,#2\}}

\def\conj{\mathrm{Conj}}

\def\Z{\mathbb Z}

\def\ldiv{\backslash}

\def\N{\mathrm{Norm}}

\def\cg#1{\equiv_\alpha}
\newcommand*\xbar[1]{%
   \hbox{%
     \vbox{%
       \hrule height 0.5pt 
       \kern0.5ex
       \hbox{%
         \kern-0.1em
         \ensuremath{#1}%
         \kern-0.1em
       }%
     }%
   }%
} 

\title{On Hayashi conjecture for connected quandles}

\author{M. Bonatto}

\address[M. Bonatto]{}

\email{marco.bonatto.87@gmail.com}

\begin{document}

\begin{abstract}
In this paper, we establish the Hayashi conjecture for several
classes of finite connected quandles. In particular, we prove
that the conjecture holds for finite nilpotent connected quandles,
for connected quandles whose left multiplication maps have order
$p_1^{k_1}p_2^{k_2}$, where $p_1,p_2$ are distinct primes, and
for latin quandles whose left multiplication maps have order
$p_1^{k_1}p_2^{k_2}p_3^{k_3}$, where $p_1,p_2,p_3$ are distinct
odd primes.
\end{abstract}
\maketitle

\section*{Introduction}

Quandles are algebraic structures consisting of a set \(Q\) endowed with a self-distributive binary operation. They were introduced independently by Joyce and Matveev in the early 1980s in connection with knot theory \cite{J,Matveev}. The axioms of a quandle encode the Reidemeister moves and they are related to algebraic and coloring invariants to knots and links. Important examples include conjugation quandles, obtained from conjugacy classes in groups, and Alexander quandles, arising from modules over Laurent polynomial rings. Since their introduction, quandles have become a subject of independent algebraic interest, with connections to group theory, topology, and universal algebra \cite{Medial, hsv}. They have also been investigated in connection with Hopf
algebras and solutions of the Yang--Baxter equation
\cite{AG,Soloviev,EGS,ESS}.

In this paper, we focus on the Hayashi conjecture for quandles. The Hayashi conjecture concerns the cycle structure of the left
multiplications of finite connected quandles. It was first formulated
by Hayashi in \cite{Hay13} and subsequently investigated in
\cite{Naq,Kaya,Lages}. Recall that, for a quandle $Q$ and an element
$x\in Q$, the left multiplication by $x$ is the permutation
\[
L_x\colon Q\longrightarrow Q,\qquad y\mapsto x*y.
\]
An orbit of $L_x$ is called \emph{regular} if its length is
$|L_x|$, the order of the permutation $L_x$. 

Since the left multiplication group
\[
\operatorname{LMlt}(Q)=\langle L_x:x\in Q\rangle
\]
acts transitively on every connected quandle, all left
multiplication maps are conjugate in $\operatorname{LMlt}(Q)$.
Consequently, they all have the same order, and the Hayashi
conjecture is equivalent to asking whether this common order occurs
as the length of an orbit of a left multiplication map.

For a finite connected quandle $Q$, we say that $Q$ has a
regular orbit if every left multiplication map has an orbit of
length equal to its order.

The conjecture can
therefore be stated as follows.

\begin{introconj}[Hayashi]
\label{conj:hayashi}
Every finite connected quandle has a regular orbit.
\end{introconj}

Several partial results on the Hayashi conjecture are already
known. In particular, Kayacan proved the conjecture for finite
connected primitive quandles \cite{Kaya}. From a combinatorial
viewpoint, Lages and Lopes established the conjecture for finite
connected quandles whose left multiplication maps have at most five
distinct cycle lengths \cite{Lages}.

In this paper, we pursue two complementary approaches. First,
we exploit structural properties of quandles (such as congruence structure or information on the generating set) to identify classes for which the
conjecture holds. Second, we investigate restrictions arising
from the prime factorization of the order of a left multiplication map.
Finally, we relate regular orbits of left multiplication maps to regular
orbits of automorphisms of finite groups, using the standard
construction of connected quandles from groups.

Following the first approach, we prove that every finite
connected locally strictly simple quandle has a regular orbit.
Recall that a quandle is called locally strictly simple if all
its proper subquandles are strictly simple. This class includes,
in particular, non-simple connected quandles of order $pq$,
as well as latin quandles of order $4p$, where $p$ and $q$
are primes \cite{LSS}.

\begin{introprop}[Proposition \ref{strictly simple2}]
Every finite connected locally strictly simple quandle has a regular orbit.
\end{introprop}

Our second approach relies on the prime factorization of the
order of a left multiplication map. Let $Q$ be a finite connected
quandle, let $a\in Q$, and write
\[
|L_a|=p_1^{k_1}\cdots p_t^{k_t},
\]
where $p_1,\ldots,p_t$ are distinct primes. By analysing the
possible orbit lengths of $L_a$, we obtain the following result.

\begin{introtheorem}
[{\normalfont\textup{Theorem \ref{cor pq}}}]Let $Q$ be a finite connected quandle and let $a\in Q$.
\begin{enumerate}
    \item[(i)] If
    \[
    |L_a|=p_1^{k_1}p_2^{k_2}
    \]
    for two distinct primes $p_1,p_2$, then $Q$ has a regular orbit.
    \item[(ii)] If $Q$ is latin and
    \[
    |L_a|=p_1^{k_1}p_2^{k_2}p_3^{k_3}
    \]
    for three distinct odd primes $p_1,p_2,p_3$, then $Q$ has a
    regular orbit.
\end{enumerate}
\end{introtheorem}

The group-theoretic viewpoint provides further criteria.
Recall that the displacement group of a quandle is defined by
\[
\operatorname{Dis}(Q)
=\langle L_xL_y^{-1}:x,y\in Q\rangle.
\]
Using the representation of connected quandles as coset
quandles, we establish a connection between the orbit structure
of a left multiplication map and that of an automorphism of a finite
group.

\begin{introcor}\ref{thm:coprime}
Let $Q$ be a finite connected quandle and let $x\in Q$. If $$\gcd\bigl(|L_x|,|\operatorname{Dis}(Q)|\bigr)=1$$ then $Q$ has a regular orbit.
\end{introcor}

We also provide a group-theoretic reformulation of the
conjecture, stated in Proposition \ref{GT Hayashi}.

\begin{introprop}[{\normalfont\textup{Proposition \ref{GT Hayashi}}}]
The following statements are equivalent:
\begin{itemize}
    \item[(i)]
    The Hayashi conjecture holds for every finite connected
    quandle.
    
    \item[(ii)] 
    For every finite group $G$ generated by a conjugacy class
    $\mathcal{C}$ and satisfying $Z(G)=1$, there exist
    $x,y\in\mathcal{C}$ such that
    \[
    \langle x\rangle\cap C_G(y)=1.
    \]
    
\end{itemize}
\end{introprop}

Our main result concerns finite nilpotent connected quandles,
where nilpotency is understood in the sense of commutator theory
developed in \cite{comm,Smith}. Recall that a quandle is
nilpotent if and only if its displacement group is nilpotent
\cite{CP}; we use this characterization throughout the paper.
The structure theory of finite nilpotent quandles enables us
to reduce the problem to quandles of prime-power order and to
exploit their central congruences and central extensions.
Combining these structural properties with the regular-orbit
theorem for automorphisms of finite nilpotent groups established
in \cite{Horo}, we obtain the following result.

\begin{introtheorem}[{\normalfont\textup{Theorem \ref{HC for nilpotent}}}]
Every finite nilpotent connected quandle has a regular orbit.
\end{introtheorem}

The proof is based on a minimal-counterexample argument.
After reducing to the case in which the quandle has prime-power
order and is faithful, we represent it as a coset quandle
associated with a finite nilpotent group and an automorphism.
We then combine the existence of a regular orbit for this
automorphism with the structure of the center of the quandle
and the behaviour of orbit lengths under central extensions.
This enables us to pass from a suitable central quotient
to the original quandle and derive the desired contradiction.

As a consequence of Theorems \ref{cor pq} and
\ref{HC for nilpotent}, the Hayashi conjecture holds for
all connected quandles of order at most $47$ contained in
the RIG library of GAP \cite{GAP4} (indeed they are either nilpotent or they satisfy the hypothesis of Thereom \ref{cor pq}).


The paper is organized as follows. In Section~1, we collect
preliminary results on left quasigroups and quandles, with
particular emphasis on the cycle lengths of left multiplication maps.
In Section~2, we study regular orbits and present reformulations
of the Hayashi conjecture. Section~3 is devoted to proving the
conjecture for several classes of quandles, including
2-generated quandles, quandles whose left multiplication maps have
orders divisible by at most three distinct primes, locally
strictly simple quandles, and primitive quandles. Finally,
in Section~4, we study nilpotent connected quandles and prove
Theorem~\ref{HC for nilpotent}.

Some of the results presented in this paper were obtained
in collaboration with Filippo Spaggiari and are also included
in his Ph.D. thesis \cite{Spa25}.

\section{Preliminary results}\label{preliminary}
\subsection{Basic definitions}

Let $I$ be a finite nonempty subset of $\mathbb{N}$.
We denote by $\lcm(I)$ and $\gcd(I)$ the least common
multiple and the greatest common divisor of the elements
of $I$, respectively. Let $n\in\mathbb{N}$ have prime
factorization
\[
n=p_1^{k_1}\cdots p_t^{k_t}.
\]
For every $i=1,\ldots,t$, we denote by
$v_{p_i}(n)=k_i$ the $p_i$-adic valuation of $n$.


Let $Q$ be a finite set, let $f\in\sym(Q)$, and let $x\in Q$.
We denote by $x^f$ the orbit of $x$ under the action of $f$.
Suppose that the cycle structure of $f$ is
\[
\{1^{k_0},l_1^{k_1},l_2^{k_2},\ldots,l_n^{k_n}\},
\]
where $l_1,\ldots,l_n$ are the distinct cycle lengths
greater than $1$. We define the \emph{profile} of $f$ as
the set
\[
p(f)=\{l_1,\ldots,l_n\}=\{|x^f|:x\in Q\}\setminus\{1\}.
\]
Thus,
\[
|f|=\operatorname{lcm}\{|x^f|:x\in Q\}
=\operatorname{lcm}(p(f)).
\]
We say that $f$ has a \emph{regular orbit witnessed by}
$x\in Q$ if $|x^f|=|f|$.

An $n$-ary operation on a set $A$ is a map
\[
f\colon A^n\longrightarrow A.
\]
An \emph{algebra} (or \emph{algebraic structure}) consists
of a nonempty set $A$ equipped with a collection of finitary
operations of prescribed arities. The collection of operation
symbols, together with their arities, is called the
\emph{signature} (or \emph{type}) of the algebra.
Two algebras have the same signature if they are equipped
with corresponding operation symbols having the same arities.

A {\it term} is a well-defined expression built from variables and operation symbols in a given signature. We write \(t(x_1,\ldots,x_n)\) to indicate that the variables occurring in \(t\) are among \(x_1,\ldots,x_n\). Given an algebra $\mathcal A=(A,\ldots)$ and a term
$t(x_1,\ldots,x_n)$, evaluating $t$ in $\mathcal A$ defines
an $n$-ary operation
\[
t_{\mathcal A}\colon A^n\longrightarrow A,
\]
called a \emph{term operation} of $\mathcal A$.
We often denote $t_{\mathcal A}$ simply by $t$ when the
underlying algebra is clear from the context. In other words,
term operations are precisely the operations obtained by
composing the fundamental operations of the algebra with
the variables. We refer to \cite[Section 4.3]{UA} for
formal definitions.

A subalgebra of $\mathcal A$ is a subset $B\subseteq A$
that is closed under all term operations; that is,
$t(x_1,\ldots,x_n)\in B$ whenever
$x_1,\ldots,x_n\in B$ and $t$ is a term operation.
An algebra $\mathcal A$ is generated by a subset $S\subseteq A$
if every element $x\in A$ can be expressed as
\[
x=t_{\mathcal A}(y_1,\ldots,y_n)
\]
for some term operation $t_{\mathcal A}$ and some
$y_1,\ldots,y_n\in S$.
We denote by $\operatorname{Sg}_{\mathcal A}(S)$
the subalgebra generated by $S$ (for groups, we use the
usual notation $\langle S\rangle$).


A \emph{congruence} of $\mathcal A$ is an equivalence
relation $\alpha$ on $A$ that is compatible with every
term operation. More precisely, for every term operation
$t_{\mathcal A}$ and all $x_1,\ldots,x_n,y_1,\ldots,y_n\in A$,
\[
x_i\,\alpha\,y_i\quad \text{ for }i=1,\ldots,n
\]
implies
\[
t_{\mathcal A}(x_1,\ldots,x_n)
\,\alpha\,
t_{\mathcal A}(y_1,\ldots,y_n).
\]

We denote by $Con(\mathcal{A})$ (or simply by $Con(A)$) the lattice of all the congruences of $\mathcal{A}$. The congruence lattice has a bottom element $0_A=\setof{(x,x)}{x\in A}$ and a top element $1_A=A\times A$. An algebra $\mathcal{A}$ is {\it simple} if $Con(\mathcal{A})=\{0_A,1_A\}$.

A map $f:\mathcal{A}\longrightarrow \mathcal{B}$ between algebras of the same type is a {\it homomorphism} if 
\begin{equation}\label{aut condition}
f(t_\mathcal{A}(x_1,\ldots,x_n))=t_\mathcal{B}(f(x_1),\ldots,f(x_n))    
\end{equation}
for every $x_1,\ldots ,x_n\in A$ and every term operation $t$. A bijective homomorphism is called {\it isomorphism}.

 In universal algebra, there is a natural correspondence
between surjective homomorphisms and congruences.
More precisely, if
$f\colon\mathcal A\to\mathcal B$ is a surjective homomorphism
between algebras of the same type, then its kernel,
\[
\ker{f}=\{(x,y)\in A\times A:f(x)=f(y)\},
\]
is a congruence on $\mathcal A$.
Conversely, every congruence $\alpha$ on $\mathcal A$
determines a quotient algebra $\mathcal A/\alpha$ and
a canonical surjective homomorphism
\[
\mathcal A\longrightarrow\mathcal A/\alpha,
\qquad a\longmapsto[a]_\alpha,
\]
where $[a]_\alpha$ denotes the equivalence class of $a$
modulo $\alpha$.
Moreover, every surjective homomorphism
$f\colon\mathcal A\to\mathcal B$ induces an isomorphism
\[
\mathcal A/\ker{f}\cong\mathcal B.
\]

A bijective homomorphism from $\mathcal A$ to itself is
called an \emph{automorphism} of $\mathcal A$.
The automorphism group of $\mathcal A$ is denoted by
$\operatorname{Aut}(\mathcal A)$, or simply by
$\operatorname{Aut}(A)$.

\begin{lemma}\label{cycles of aut}
Let $\mathcal{A}$ be a finite algebra, $h\in \aut{\mathcal{A}}$, $n\in \mathbb{N}$, $x_1,\dots, x_n\in A$, and $t$ an $n$-ary term operation of $A$.
\begin{enumerate}[label=(\roman*)]
    \item If $z=t(x_1,\ldots, x_n)$, then $|z^h|$ divides $\lcm\setof{|x_i^h|}{i=1,\ldots,n}$.
    \item If $A=\sg(x_1,	\ldots, x_n)$ then $|h|=\lcm \setof{|x_i^h|}{i=1,\ldots,n}$.
    \item $Fix(h)=\setof{x\in A}{h(x)=x}$ is a subalgebra of $A$
    \end{enumerate}
    
\end{lemma}
\begin{proof}
    Denote by $r=\lcm\setof{|x_i^h|}{i=1,\ldots,n}$. Note that $h^s(z)=z$ if and only if $s$ divides $|z^h|$.
    
   (i) Since $r$ is a common multiple of
$|x_1^h|,\ldots,|x_n^h|$, we have
$h^r(x_i)=x_i$ for every $i=1,\ldots,n$.
Using the fact that $h$ is an automorphism, we obtain
\[
\begin{aligned}
h^r(z)
&=h^r(t(x_1,\ldots,x_n))=t(h^r(x_1),\ldots,h^r(x_n))=t(x_1,\ldots,x_n)=z.
\end{aligned}
\]
Therefore, $|z^h|$ divides $ r$.

(ii) Since
\[
|h|=\operatorname{lcm}\{|x^h|:x\in A\},
\]
we have $|x_i^h|$ divides $|h|$ for every $i=1,\ldots,n$.
Hence $r$ divides $|h|$. Conversely, since $x_1,\ldots,x_n$ generate $A$,
every element of $A$ is obtained by evaluating a term
operation at these generators. By item~(i), the length
of the orbit of every element of $A$ divides $r$.
Consequently, $|h|=\operatorname{lcm}\{|x^h|:x\in A\}$ divides $r$. Combining the two divisibilities, we obtain $|h|=r$.

(iii) If $x_1,\ldots x_n\in Fix(h)$ then $\lcm\{|x_i^h|,\, i=1,\ldots,n\}=1$. So by (i) $t(x_1,\ldots,x_n)\in Fix(h)$ for every term operation $t$. Hence $Fix(h)$ is a subalgebra of $A$.
\end{proof}

Let $G$ be a group and let $g\in G$. We denote by
$\widehat g$ the inner automorphism induced by $g$,
namely the map
\[
\widehat g\colon G\longrightarrow G,\qquad
x\longmapsto gxg^{-1}.
\]
If $H$ is a normal subgroup of $G$ invariant under
an automorphism $f$ of $G$, that is,
$f(H)=H$, then the map
\[
f_H\colon G/H\longrightarrow G/H,\qquad
xH\longmapsto f(x)H,
\]
is a well-defined automorphism of the quotient group $G/H$.

An action of a group $G$ on a set $Q$ is called
\emph{transitive} if, for every $x,y\in Q$, there exists
$g\in G$ such that $g(x)=y$.
An equivalence relation $\alpha$ on $Q$ is
\emph{$G$-invariant} if
\[
x\,\alpha\,y\quad\Longrightarrow\quad
g(x)\,\alpha\,g(y)
\]
for every $g\in G$ and every $x,y\in Q$.
The action of $G$ on $Q$ is called \emph{primitive} if it
is transitive and the only $G$-invariant equivalence
relations are $0_Q$ and $1_Q$.
We denote by
\[
G_x=\{g\in G:g(x)=x\}
\]
the stabilizer of $x$, and by
\[
x^G=\{g(x):g\in G\}
\]
the orbit of $x$ under the action of $G$.

\subsection{Left quasigroups and quandles}

A \emph{left quasigroup} is a set $Q$ equipped with two
binary operations, $*$ and $\ldiv$, satisfying
\begin{equation}\label{LQG id}
x*(x\ldiv y)=y=x\ldiv(x*y).
\end{equation}

Given a left quasigroup $(Q,\{*,\ldiv\})$, we define
the left and right multiplication maps by
\[
L_x\colon y\mapsto x*y,
\qquad
R_x\colon y\mapsto y*x,
\]
for every $x\in Q$. By \eqref{LQG id}, the map $L_x$
is a permutation of $Q$, whose inverse is given by
\[
L_x^{-1}(y)=x\ldiv y
\]
for every $y\in Q$.
The \emph{left multiplication group} of $Q$ is
\[
\operatorname{LMlt}(Q)=\langle L_x:x\in Q\rangle.
\]
We usually write $Q$ instead of $(Q,\{*,\ldiv\})$.
When no ambiguity can arise, we also write $xy$ instead
of $x*y$.

The \emph{Cayley kernel} of $Q$ is the equivalence relation
$\lambda_Q$ defined by
\[
x\,\lambda_Q\,y
\quad\Longleftrightarrow\quad
L_x=L_y.
\]

We say that a left quasigroup $Q$ is:
\begin{enumerate}[label=(\roman*)]
    \item {\it faithful} if $\lambda_Q=0_Q$;
    
    \item {\it homogeneous} if $\aut{Q}$ is transitive on $Q$;
    \item {\it connected} if $\lmlt(Q)$ is transitive on $Q$;
    \item {\it superfaithful} (resp.  superconnected) if every subalgebra of $Q$ is faithful (resp. connected);
    \item {\it latin} if $R_x$ is bijective for every $x\in Q$;
    \item {\it idempotent} if the identity $x*x\approx x$ holds in $Q$.
\end{enumerate}


%
%

A left quasigroup $Q$ is called a \emph{rack} if it satisfies
the identity
\begin{equation}\label{rack id}
x*(y*z)\approx (x*y)*(x*z).
\end{equation}
Recall that a permutation $h\in\operatorname{Sym}(Q)$
is an automorphism of $Q$ if and only if
\[
h(x*y)=h(x)*h(y)
\]
for every $x,y\in Q$. Equivalently,
\[
L_{h(x)}=hL_xh^{-1}
\]
for every $x\in Q$.
Consequently, $Q$ is a rack if and only if
$L_x\in\operatorname{Aut}(Q)$ for every $x\in Q$.
In particular, $\operatorname{LMlt}(Q)\leq\operatorname{Aut}(Q)$.
Indeed, identity \eqref{rack id} is equivalent to
\begin{equation}\label{id rack 2}
L_{x*y}=L_{L_x(y)}=L_x L_y L_x^{-1}    
\end{equation}
for every $x,y\in Q$. Idempotent racks are called {\it quandles}.

Several constructions of quandles arise from groups and
their automorphisms. We recall some of the main examples below.
\begin{example}\label{projection}
\text{}\\
\begin{itemize}[topsep=0pt, partopsep=0pt, parsep=0pt]
    \item[(i)] 
A set $S$ equipped with the operation
\[
x*y=y
\]
for all $x,y\in S$ is a quandle, called the
\emph{projection quandle}.

\item[(ii)] Let $G$ be a group and let $S\subseteq G$ be a subset closed under
conjugation (for example, a union of conjugacy classes
of $G$). The operation
\[
x*y=xyx^{-1}
\]
makes $S$ into a quandle, denoted by $\operatorname{Conj}(S)$. 

\end{itemize}

\end{example}

If $Q$ is a quandle, then
$\{L_x:x\in Q\}$ is a subset of $\operatorname{LMlt}(Q)$
that is closed under conjugation according to
\eqref{rack id}. Moreover, it implies that the map
\[
Q\longrightarrow\{L_x:x\in Q\},
\qquad x\longmapsto L_x,
\]
is a rack homomorphism. Its kernel is precisely
$\lambda_Q$, which is therefore a congruence.
This property does not hold for arbitrary left quasigroups.
 Moreover, if $Q$ is faithful, then
\[
Q\cong\operatorname{Conj}(\{L_x:x\in Q\}),
\]
since the map $x\mapsto L_x$ is a quandle isomorphism.

If $\alpha$ is a congruence of $Q$ satisfying
$\alpha\leq\lambda_Q$, we say that $Q$ is a
\emph{cover} of $Q/\alpha$.
More generally, a quandle homomorphism
$f\colon Q\to Q'$ is called a covering map if
$\ker{f}\leq\lambda_Q$.
For further details on quandle covers, see
\cite{Eisermann,covering_paper,onsimply}.

\begin{example}\label{basic ex}

Let $G$ be a group.
\begin{enumerate}

\item[(ii)] Let $f\in\operatorname{Aut}(G)$ and let
$H\leq\operatorname{Fix}(f)=\{x\in G:f(x)=x\}$.
The quotient set $G/H$, endowed with the operation
\[
xH*yH=xf(x^{-1}y)H,
\]
is a quandle. We denote this quandle by
$\mathcal Q(G,H,f)$ and refer to such quandles as
\emph{coset quandles}. The class of quandles that admit
such a representation coincides with the class of
homogeneous quandles \cite{J}.


\item[(iii)] A quandle of the form
$Q=\mathcal Q(G,1,f)$ is usually denoted by
$\mathcal Q(G,f)$ and is called a \emph{principal quandle}.
If $G$ is abelian, then $Q$ is called an
\emph{affine quandle}, and we use the notation
$\operatorname{Aff}(G,f)$.

\item[(iv)] Let $Q=\mathcal Q(G,H,f)$ and let $K\leq H$.
Then the quandle $Q'=\mathcal Q(G,K,f)$ is a cover of
$Q$ \cite[Lemma 4.1]{covering_paper}.

\end{enumerate}
\end{example}
In particular, every connected quandle admits a representation
as a coset quandle.
\begin{theorem}\cite{J}
Let $Q$ be a connected quandle and $a\in Q$. Then $Q\cong \mathcal{Q}(\dis(Q),\dis(Q)_a,\widehat{L_a})$.
\end{theorem}

\begin{remark}
If $Q$ is a faithful connected quandle, then
$\operatorname{Dis}(Q)_a
=\operatorname{Fix}(\widehat{L_a})
=C_{\operatorname{Dis}(Q)}(L_a)$
for every $a\in Q$. Indeed, for every
$h\in\operatorname{Dis}(Q)$, faithfulness gives
\[
h(a)=a
\quad\Longleftrightarrow\quad
L_{h(a)}=L_a
\quad\Longleftrightarrow\quad
hL_ah^{-1}=L_a.
\]
Thus, $Q$ can be represented as
\[
\mathcal Q(G,\operatorname{Fix}(f),f),
\]
where $G=\operatorname{Dis}(Q)$ and
$f=\widehat{L_a}$. We will use this representation
for faithful connected quandles without further comment.
\end{remark}

Let $Q$ be a quandle and let $\alpha$ be a congruence
of $Q$. Every equivalence class of $\alpha$ is a
subquandle. Indeed, if $x\,\alpha\,y$, then $$x*y\,\alpha\,x*x=x \text{ and } x\ldiv y\,\alpha \,x\ldiv x=x.$$ So the class of $x$ with respect to $\alpha$ is closed with respect to $*$ and $\ldiv$.  Moreover, $\alpha$ induces a canonical group
homomorphism
\[
\pi_\alpha\colon
\operatorname{LMlt}(Q)\longrightarrow
\operatorname{LMlt}(Q/\alpha),
\qquad
L_x\longmapsto L_{[x]_\alpha}.
\]
This homomorphism satisfies
\[
\pi_\alpha(h)([x]_\alpha)=[h(x)]_\alpha
\]
for every $h\in\operatorname{LMlt}(Q)$ and $x\in Q$.
We denote its kernel by $\operatorname{LMlt}^\alpha$.
Explicitly,
\[
\operatorname{LMlt}^\alpha
=
\{h\in\operatorname{LMlt}(Q):
h(x)\,\alpha\,x\text{ for all }x\in Q\}.
\]

Moreover, we define the \emph{displacement group relative
to $\alpha$} by
\[
\operatorname{Dis}_\alpha
=
\langle L_xL_y^{-1}:x\,\alpha\,y\rangle.
\]
We write $\operatorname{Dis}(Q)$ for
$\operatorname{Dis}_{1_Q}$ and call it the
\emph{displacement group} of $Q$.
The displacement group, also known as the
\emph{transvection group}, encodes several structural
properties of a quandle and provides a useful tool for
studying quandles from a group-theoretic perspective
(see, for instance, \cite{CP,Medial}).

For every quandle $Q$, the orbits of
$\operatorname{LMlt}(Q)$ and $\operatorname{Dis}(Q)$
coincide. Moreover, if $Q=\mathcal Q(G,H,f)$, then
the action of $\operatorname{Dis}(Q)$ on $G/H$ is
given by the canonical left action of
\[
[G,f]=\langle xf(x)^{-1}:x\in G\rangle.
\]

Let $N\trianglelefteq \lmlt(Q)$. We can define the following equivalence relation on $Q$ based on $N$:
\begin{align*}
x\, \mathcal{O}_N\, y &\text{ if and only if } y=n(x) \text{ for some }n\in N.
\end{align*}

For racks, the equivalence relation defined above is a congruence for every $$N$$. For a more general treatment in the setting
of left quasigroups, see also \cite{semimedial}.




A congruence $\alpha$ of a quandle $Q$ is called
\emph{order-preserving} (or an \emph{OP-congruence})
if
\[
|L_x|=|L_{[x]_\alpha}|
\]
for every $x\in Q$.
Moreover, $\alpha$ is an OP-congruence if and only if $\langle L_x\rangle\cap\operatorname{LMlt}^\alpha=1$ for every $x\in Q$. Indeed, $L_{[x]_\alpha}^k=1
$ if and only if 
$L_x^k\in\operatorname{LMlt}^\alpha$.

One of the main results of \cite{covering_paper} states
that quandle covering maps preserve the orders of left
multiplication maps. We reformulate this result in terms of
OP-congruences.

\begin{theorem}\cite[Theorem 4.15]{covering_paper}\label{lambda is strict}
 Let $Q$ be a connected quandle and $\alpha\leq \lambda_Q$. Then $\alpha$ is an OP-congruence.  
\end{theorem}

 

A finite connected quandle $Q$ is called \emph{OP-free}
if it has no OP-congruences but $0_Q$. 
In particular, every OP-free quandle is faithful.


A quandle is called \emph{strictly simple} if it has no
proper nontrivial subquandles; equivalently, its only
subquandles are the one-element subquandles and the
whole quandle.

Finite strictly simple quandles are precisely the
following:

\begin{itemize}
    \item[(i)]
    The unique projection quandle of order $2$.
    
    \item[(ii)] 
    Finite simple latin quandles, which coincide with
    finite simple affine quandles of the form
    $\operatorname{Aff}(\mathbb Z_p^n,f)$, where $p$
    is a prime and $f$ acts irreducibly on
    $\mathbb Z_p^n$.
    
\end{itemize}
In particular, every strictly simple quandle with more
than one element is generated by any pair of distinct
elements (see \cite{Principal} for further details).

A quandle is called \emph{locally strictly simple} if
every proper subquandle is strictly simple. This class
of quandles was studied in \cite{LSS}.
Note that every strictly simple quandle is simple,
whereas a locally strictly simple quandle need not be
simple. Indeed, there exist nonsimple locally strictly
simple quandles of orders $4p$ and $pq$, where $p$ and
$q$ are primes \cite{LSS}.

\begin{lemma}\label{on simple LSS}
Let $Q$ be a finite connected locally strictly simple quandle and $a\in Q$. If $Q$ is simple, then $Q=\sg(Fix(L_a),x)$ for every $x\notin Fix(L_a)$. 
\end{lemma}

\begin{proof}
We can assume that $Fix(L_a)\neq Q$ since $Q$ is connected.

If $Fix(L_a)\neq \{a\}$, then
$\{a\}\subsetneq Fix(L_a)\subsetneq \sg(Fix(L_a),x)\subseteq Q$
for every $x\notin Fix(L_a)$. Thus, $\sg(Fix(L_a),x)$ has a proper subquandle, and hence
$\sg(Fix(L_a),x)=Q$, since $Q$ is locally strictly simple.

Assume that $Fix(L_a)=\{a\}$. Then $\sg(a,x)$ is a strictly simple latin quandle for every $x\neq a$ (if $x\notin Fix(L_a)$, then $\sg(a,x)$ cannot be the unique projeciton quandle of order $2$). Hence, every pair of distinct elements of $Q$ generates a latin quandle. Thus, $Q$ is latin (see Lemma 1.7 of \cite{Super}) and, according to \cite{Principal}, $Q$ is strictly simple. Therefore, $Q$ is generated by $a$ and $x$ for every $x\neq a$, and consequently
$Q=\sg(a,x)=\sg(Fix(L_a),x)$.
\end{proof}

We now turn our attention to generating sets of quandles. First, let us recall a general result concerning subquandles generated by a given subset.

\begin{lemma}\cite[Corollary 6.4]{semimedial}\label{SG}
    Let $Q$ be a quandle, $S\subseteq Q$ and $H=\langle L_x,\, x\in S\rangle$. Then
    $$\sg(S)=\setof{h(x)}{h\in H,\, x\in S}$$
\end{lemma}



    \begin{proposition}\label{generators modulo lambda}
Let $Q$ be a connected quandle, $\beta$ be a congruence of $Q$ and $S\subseteq Q$. 
\begin{itemize}
\item[(i)] $Q/\beta$ is generated by $\setof{[x]_\beta}{x\in S}$ if and only if $Q$ is generated by $S\cup \setof{z\in Q}{z\, \beta\, y}$ for any $y\in S$.
\item[(ii)] If $\beta\leq \lambda_Q$ then $Q$ is generated by $S$ if and only if $Q/\beta$ is generated by $\setof{[x]_\beta}{x\in S}$.   
\end{itemize}
\end{proposition}

\begin{proof}

Note that
$$[t(z_1,\ldots,z_n)]_\beta=t([z_1]_\beta,\ldots,[z_n]_\beta)$$
for every $z_1,\ldots,z_n\in Q$ and every term operation $t$. Hence if $S$ generates $Q$ then the set $\setof{[x]_\beta}{x\in S}$ generates $Q/\beta$. This proves the forward implication of (ii).

Let $y\in Q$, we define $S_y=S\cup \setof{z\in Q}{z\, \beta\, y}$.

(i) The images under the canonical map $x\mapsto [x]_\beta$ of $S$ and $S_y$ coincide for every $y\in S$. Hence if $Q$ is generated by $S_y$ then $Q/\beta$ is generated by $\setof{[x]_\beta}{x\in S}$, according to the previous argument. 

On the other hand, if $Q/\beta$ is generated by $\setof{[x]_\beta}{x\in S}$, then $\lmlt(Q/\beta)$ is generated by $\setof{L_{[x]_\beta}}{x\in S}$ (see \cite[Lemma 5.3]{semimedial}). Hence, every element of $\lmlt(Q)$ has the form $th$, where $t\in K=\langle L_x\mid x\in S\rangle$ and $h\in \lmlt^\beta$. In particular, $K$ acts transitively on the blocks of $\beta$, and $t$ maps the block $[x]_\beta$ onto the block $[t(x)]_\beta$. Thus, for every $z\in Q$, there exist $t\in K$ and $y'\,\beta\,y$ such that $z=t(y')$. Hence, by Lemma \ref{SG}, $z\in \sg(S_y)$ for every $y\in S$.

(ii) Let $Q/\beta$ be generated by $\setof{[x]_\beta}{x\in S}$. According to (i) the quandle $Q$ is generated by $S_y$ for some $y\in S$. Then, using again Lemma 5.3 of \cite{semimedial} we have that $\lmlt(Q)$ is  generated by $T=\setof{L_{x},L_z }{x\in S,\, z\,\beta \,y}$ The set $T$ coincides with $\setof{L_{x} }{x\in S}$, since $L_z=L_y$ for every $z\,\beta \, y$. The quandle $Q$ is connected, therefore $z=h(y)$ for some $h\in \langle L_x,\, x\in S\rangle$ and so $Q$ is generated by $S$ (see Lemma \ref{SG}).
\end{proof}

\subsection{The profile of a quandle}\label{conj}
Let $Q$ be a finite connected (resp. homogeneous) quandle. Then, for every $x,y\in Q$, there exists $h\in \lmlt(Q)$ (resp. $h\in \aut{Q}$) such that $y=h(x)$. Hence,
\[
L_y=L_{h(x)}=hL_xh^{-1}.
\]
That is, the left multiplication maps of $Q$ are all conjugate and therefore have the same cycle structure. Accordingly, we define the {\it profile of $Q$} by $p_Q=p(L_a)$, where $a\in Q$.

The order of left multiplications of quandles is determined by the length of the orbits of its generators.

\begin{corollary}\label{cycles and generators}
Let $Q$ be a quandle generated by $x_1,	\ldots, x_n$. Then $$|L_a|=\lcm\setof{|x_i^{L_a}|}{i=1,\ldots,n}$$ for every $a\in Q$.
\end{corollary}

\begin{proof}
It follows by Lemma \ref{cycles of aut}(ii) since $L_a\in \aut{Q}$.
\end{proof}

The following result is inspired by Lemma 3.1 of \cite{Bors}.
\begin{lemma}\label{on v_p}
Let $Q$ be a quandle, $a,x,y\in Q$, $p$ be a prime such that $v_p(|y^{L_a}|)<v_p(|x^{L_a}|)$. Then: 

\begin{itemize}
    \item[(i)] 
$v_p(|yx^{L_a}|)=v_p(|x^{L_a}|)$. 
\item[(ii)] If $Q$ is latin then $v_p(|xy^{L_a}|)=v_p(|x^{L_a}|)$. 
\end{itemize}
\end{lemma}

\begin{proof}
Let $k=v_p(|x^{L_a}|)$. Then $\lcm(|x^{L_a}|,|y^{L_a}|)=p^{k}m$ for some $m$ coprime with $p$. According to Lemma \ref{cycles of aut}(i) then $|xy^{L_a}|$ and $|yx^{L_a}|$ divide $p^km$, so
$$L_a^{p^km}(yx)=yx,\quad L_a^{p^km}(xy)=xy,$$ 
and in particular $v_p(|yx^{L_a}|),v_p(|xy^{L_a}|)\le k$. On the other hand, $v_p(|y^{L_a}|)<v_p(|x^{L_a}|)$, so $L_a^{p^{k-1}m}(y)=y$. 

(i) Assume by contradiction that $v_p(|yx^{L_a}|)<k$, then $L_a^{p^{k-1}m}(yx)=yx$. On the other hand, $z=L_a^{p^{k-1}m}(x)\neq x$ and so as $L_a$ is an automorphism of $Q$ we have $$L_a^{p^{k-1}m}(yx)=L_a^{p^{k-1}m}(y)L_a^{p^{k-1}m}(x)=yz\neq yx,$$ 
since $L_y$ is injective. Thus, $v_p(|yx^{L_a}|)=k$. 

(ii) Assume by contradiction that $v_p(|xy^{L_a}|)<k$, then $L_a^{p^{k-1}m}(xy)=xy$. On the other hand, $z=L_a^{p^{k-1}m}(x)\neq x$ and so $$L_a^{p^{k-1}m}(xy)=L_a^{p^{k-1}m}(x)L_a^{p^{k-1}m}(y)=zy\neq xy,$$ since $Q$ is latin (i.e. $R_y$ is injective). Thus, $v_p(|xy^{L_a}|)=k$.
\end{proof}
In essence, Lemma \ref{on v_p} can be stated as follows: if $Q$ is latin and
$v_p(|x^{L_a}|)\neq v_p(|y^{L_a}|)$ for some prime $p$, then
\[
v_p(|(xy)^{L_a}|)=
\max\{v_p(|x^{L_a}|),v_p(|y^{L_a}|)\}.
\] The hypothesis $v_p(|y^{L_a}|)\neq v_p(|x^{L_a}|)$ is necessary in Lemma \ref{on v_p}. Indeed, 
\[
L_a^m(x\backslash a)=L_a^m(x)\backslash a.
\]
for every $x\in Q$ and in a latin quandle the map $x\mapsto x\backslash a$ is bijective (see \cite{Middle}). Therefore, $L_a^m(x\backslash a)=x\backslash a$ if and only if $L_a^m(x)=x$. Thus $v_p(|x^{L_a}|)=v_p(|(x\backslash a)^{L_a}|)$, but $v_p(x(x\backslash a)^{L_a})=v_p(a^{L_a})=0$ for every prime $p$ and every $x,a\in Q$. Moreover, note that we can replace $L_a$ by any automorphism of left quasigroup in the statement of Lemma \ref{on v_p} and the same proof works as well. 

\begin{corollary}\label{coprime}
    Let $Q$ be a finite latin quandle, $a,x,y\in Q$ and $l\in p_Q$. 
    
    \begin{itemize}
        \item[(i)] 
    If $\gcd\{|x^{L_a}|,|y^{L_a}|\}=1$ then $|xy^{L_a}|=|x^{L_a}||y^{L_a}|$.

\item[(ii)] Either $l$ divides $\max p_Q$ or there exists a prime $p$ such that $v_p(l)=v_p(\max p_Q)$. 

\item[(iii)] $\gcd\{l,\max p_Q\}>1$.
        \end{itemize}

\end{corollary}
\begin{proof}
Let $Q$ be a latin quandle and $a,x,y\in Q$. As we pointed out above, Lemma \ref{on v_p} implies that $v_p(|xy^{L_a}|)=\max\{v_p(|x^{L_a}|),v_p(|y^{L_a}|)\}$ provided $v_p(|x^{L_a}|)\neq v_p(|y^{L_a}|)$.

(i) If $\gcd\{|x^{L_a}|,|y^{L_a}|\}=1$ then $v_p(|x^{L_a}|)\neq v_p(|y^{L_a}|)$ for every prime $p$. So the statement follows directly from the observation above.

  (ii)  Let $m=\max p_Q$. Assume that $ l \in p_Q$ and let $|y^{L_x}|=m$ and $|z^{L_x}|=l$  (recall that $l\neq 1$). If $l$ does not divide $m$ and $v_p(l)\neq v_p(m)$ for every $p$ then  $v_q(yz^{L_a})=\max\{v_q(l),v_q(m)\}$ for every prime $q$ and so $|yz^{L_a}|=\lcm\{m,l\}>m$, contradiction. 

  (iii) It follows directly from (ii).
\end{proof}

We slightly improve one of the main result in \cite{Naq} (the same result can also be found in \cite{Lages}).

\begin{proposition}\label{partition p(Q)}
Let $Q$ be a finite connected quandle with profile $p_Q=I\cup J$, where $I,J\neq\emptyset$, and let $a\in Q$. Then one of the following holds:
\begin{itemize}
\item[(i)] $\lcm(I)$ divides $\lcm(J)$ and $|L_a|=\lcm(J)$;
\item[(ii)] $\lcm(J)$ divides $\lcm(I)$ and $|L_a|=\lcm(I)$. 
\end{itemize}
\end{proposition}

\begin{proof}

Let $a\in Q$, $u=\lcm(I)$, and $v=\lcm(J)$. According to Lemma \ref{cycles of aut}(iii), $Fix(L_a^u)$ and $Fix(L_a^x)$ are subquandles as $L_a^u,L_a^v\in \aut{Q}$. Then
\[
Q=Fix(L_a^u)\cup Fix(L_a^v),
\]
since $|x^{L_a}|$ belongs either to $I$ or to $J$ for every $x\in Q$.  Therefore, for every $x\in Q$, either $L_a^u(x)=x$ or $L_a^v(x)=x$. However, a connected quandle cannot be expressed as the union of two proper subquandles (see \cite[Lemma 3.3]{Naq}). Hence, either $Q=Fix(L_a^u)$ or $Q=Fix(L_a^v)$. In the first case, $|L_a|=\lcm(I)$, and therefore $v$ divides $u$. Otherwise, $u$ divides $v$.
%
\end{proof}
%
%
%
%
%
%
%
%
%
We are going to exploit Proposition \ref{partition p(Q)} by defining suitable partitions of the profile of a quandle in order to establish some restrictions on the profile itself.

Let $Q$ be a connected quandle with profile $p_Q$, and let $n\in\mathbb{N}$. We define
\[
p_Q(n)=\setof{m\in p_Q}{n\mid m}.
\]

\begin{lemma}\label{coprimal}
Let $Q$ be a finite connected quandle, $p$ be a prime and $k\in \mathbb{N}$ such that $p^k$ divides $|L_a|$.  Then 
 $|L_a|=  \lcm (p_Q(p^k))$.
\end{lemma}

\begin{proof}
Note that $p_Q(p^k)\neq\emptyset$ whenever $p^k$ divides $|L_a|$. If $p_Q=p_Q(p^k)$, we are done, since $|L_a|=\lcm(p_Q)$. Otherwise, let
\[
I=p_Q(p^k),\qquad J=p_Q\setminus p_Q(p^k),
\]
and set $u=\lcm(I)$ and $v=\lcm(J)$. Clearly $p_Q=I\cup J$, so according to Lemma \ref{partition p(Q)} either $u$ divides  $v$ or $v$ divides $u$.
Note that $p^k \mid  u$ so if we had $u\mid v$ then also $p^k$ divides $v$ and  so there exist an element $s\in J$ such that $p^k$ divides $s$, which is against the definition of $J$. So we must have $v$ divides $u$ and consequently $|L_a|=u$.
\end{proof}
Let $Q$ be a finite quandle such that $|L_a|=p_1^{k_1}\cdots p_t^{k_t}$, and let $I\subseteq\{1,\dots, t\}$ be a set of indices. We denote by
$$Q[I]=\setof{x\in Q}{p_{i}^{k_{i}} \mid |x^{L_a}|\, \text{for every } i\in I}$$
If $I=\{i_1,\dots,i_k\}$, then we denote $Q[I]$ simply by $Q[i_1,\dots, i_k]$. Note that:
    \begin{enumerate}
        \item[(i)] if $I\subseteq J$ then $Q[J]\subseteq Q[I]$.
        \item[(ii)] $Q[I]\cap Q[J]= Q[I\cup J]$ for all $I,J\subseteq\{1,\ldots,t\}$.
        \item[(iii)] $Q$ has a regular orbit if and only if $Q[1,\dots t]\neq\emptyset$.
        \item[(iv)] $Q[i]\neq\emptyset$. Indeed, if $p_i^{k_i}$ divides $ |L_a|=\lcm(p_Q)$, then there exists $s\in p_Q$ such that $p_i^{k_i}$ divides $ s$. Since $s$ is an orbit length in the profile, there exists $x\in Q$ such that $s=|x^{L_a}|$, and hence $x\in Q[i]$.
    \end{enumerate}

\begin{proposition}\label{minor Hayashi}
Let $Q$ be a finite connected quandle, $a\in Q$ and $p_i,p_j$ be a pair of primes dividing $|L_a|$. Then $Q[i,j]\neq \emptyset$.
\end{proposition}

\begin{proof}

According to Lemma \ref{coprimal}, we have
\[
|L_a|=\lcm\bigl(p_Q(p_i^{k_i})\bigr),
\]
where $k_i=v_{p_i}(|L_a|)$. Thus, there exists $s\in p_Q(p_i^{k_i})$ such that $p_j^{k_j}$ divides $ s$, where $k_j=v_{p_j}(|L_a|)$. Consequently, $p_i^{k_i}p_j^{k_j}$ divides $ s$. Since $s\in p_Q$ is the length of an orbit of some element $x\in Q$, there exists $x\in Q$ such that $p_i^{k_i}p_j^{k_j}$ divides $|x^{L_a}|$, and hence $x\in Q[i,j]$.
%
\end{proof}

%
%

For latin quandles we can extend Proposition \ref{minor Hayashi}.
\begin{proposition}\label{Q_pqr}
Let $Q$ be a latin quandle, $a\in Q$. If $|L_a|$ is odd and $p_i,p_j,p_l$ are primes dividing $|L_a|$ then $Q[i,j,l]\neq \emptyset$.
%
\end{proposition}

\begin{proof}
According to Proposition \ref{minor Hayashi}, $Q[i,j]\neq\emptyset$ for every pair of distinct indices $i,j\in\{1,\ldots,t\}$. Assume, for a contradiction, that $Q[i,j,\ell]=\emptyset$. In particular,
\[
Q[j,\ell]\cap Q[i,\ell]=Q[i,j,\ell]=\emptyset.
\]
However, for $x\in Q[i,j]$ and $y\in Q[j,\ell]$, we have
\[
p_i^{k_i}p_j^{k_j}\mid |x^{L_a}|
\quad\text{and}\quad
p_j^{k_j}p_\ell^{k_\ell}\mid |y^{L_a}|,
\]
whereas $p_\ell^{k_\ell}\nmid |x^{L_a}|$ and $p_i^{k_i}\nmid |y^{L_a}|$, since
$Q[j,\ell]\cap Q[i,\ell]=\emptyset$.
Therefore,
\[
v_{p_i}(|x^{L_a}|)>v_{p_i}(|y^{L_a}|)
\quad\text{and}\quad
v_{p_\ell}(|y^{L_a}|)>v_{p_\ell}(|x^{L_a}|).
\]
By Lemma \ref{on v_p}(i) and (ii), it follows that
\[
v_{p_i}(|(xy)^{L_a}|)=v_{p_i}(|x^{L_a}|)
\quad\text{and}\quad
v_{p_\ell}(|(xy)^{L_a}|)=v_{p_\ell}(|y^{L_a}|).
\]
Thus, $xy\in Q[i,\ell]$ and so $Q[i,j]*Q[j,l]\subseteq Q[i,l]$. Similarly, one obtains
\[
Q[i,j]*Q[i,\ell]\subseteq Q[j,\ell].
\]
Consequently, for every $x\in Q[i,j]$, the map $L_x$ gives a bijection between the disjoint sets $Q[i,\ell]$ and $Q[j,\ell]$. So, the orbit of every $y\in Q[i,j]$ under $L_x$ has even length. This contradicts the assumption that $|L_x|$ is odd.
%
%
\end{proof}

\section{The Hayashi conjecture}

\subsection{Regular orbits}

We say that a connected quandle \emph{$Q$ has a regular orbit} if $L_a$ has a regular orbit for some $a\in Q$. In this section we investigate some necessary and sufficient conditions for a quandle to have a regular orbit.

\begin{lemma}\label{centralizers}
Let $Q$ be a quandle and $x,y\in Q$.  
\begin{itemize}
\item[(i)] If $L_x^n(y)=y$ then $L_x^n=L_{yx}^n$.
\item[(ii)] If $n=|y^{L_x}|$ and $m=|x^{L_y}|$ then $\langle L_x\rangle \cap \langle L_y\rangle = \langle L_x^{n}\rangle\cap \langle L_y^m\rangle$.
\end{itemize}
\end{lemma}

\begin{proof}
(i) Let $L_x^n(y)=y$.  Then $L_y=L_{L_x^n(y)}=L_x^n L_yL_x^{-n}$, so $L_yL_x^nL_y^{-1}=L_x^n$. Therefore $L_{yx}^n=L_y L_x^n L_y^{-1}=L_x^n$.
%
%
%

(ii) It is enough to prove that $\langle L_x\rangle \cap \langle L_y\rangle \leq \langle L_x^n\rangle \cap \langle L_y^m\rangle$. Note that $\langle L_x\rangle_y=\langle L_x^n\rangle$. Indeed $L_x^n$ fixes $y$ and if $L_x^r(y)=y$, then $n=|y^{L_x}|$ divides $r$ and so $L_x^r\in\langle L_x^n\rangle$. Then we have $\langle L_x\rangle \cap \langle L_y\rangle\leq \langle L_x\rangle_y=\langle L_x^n\rangle$. Switching the role of $x$ and $y$, we obtain that $\langle L_x\rangle \cap \langle L_y\rangle \le \langle L_y^m\rangle$. 
\end{proof}

The statements in items (i) and (ii) of the following proposition have already been proved in \cite[Proposition 5]{Kaya}.

\begin{proposition}
    \label{orbit and left multiplications}
Let $Q$ be a finite connected quandle. 
\begin{itemize}
\item[(i)] If $\langle L_x\rangle \cap \langle L_x\rangle^{L_y}=1$ for some $x,y\in Q$ then $Q$ has a regular orbit.
\item[(ii)] If $Q$ has a regular orbit then there exists $x,y\in Q$ such that $\langle L_x\rangle \cap \langle L_y\rangle=1$.
\item[(iii)] If $Q$ is a latin quandle and there exist $x,y\in Q$ such that $\langle L_x\rangle\cap\langle L_y\rangle=1$, then $Q$ has a regular orbit.
\end{itemize}
\end{proposition}

\begin{proof}
(i) Let $m=|y^{L_x}|$, and observe that $m$ divides $|L_x|$. By Lemma \ref{centralizers}(i), we have
\[
L_x^m=L_{yx}^m=L_yL_x^mL_y^{-1}
\in \langle L_x\rangle\cap\langle L_x\rangle^{L_y}=1.
\]
Thus, $L_x^m=1$, so $|L_x|$ divides $m$. Since $m$ also divides $|L_x|$, we conclude that $m=|L_x|$, and hence $L_x$ has a regular orbit witnessed by $y$.

(ii) Let $y$ be a witness of a regular orbit of $L_x$, and set $n=|y^{L_x}|=|L_x|$ and $m=|x^{L_y}|$. By Lemma \ref{centralizers}(ii), we have
\[
\langle L_x\rangle\cap\langle L_y\rangle
=\langle L_x^n\rangle\cap\langle L_y^m\rangle
=\langle 1\rangle\cap\langle L_y^m\rangle
=1.
\]
%


(iii) Let $Q$ be a latin quandle and suppose that
$\langle L_x\rangle\cap\langle L_y\rangle=1$ for some $x,y\in Q$.
Since $Q$ is latin, there exists $z\in Q$ such that $y=zx$.
Consequently, $L_y=L_z L_x L_z^{-1}$ and so
\[
\langle L_x\rangle\cap\langle L_x\rangle^{L_z}
=\langle L_x\rangle\cap\langle L_y\rangle
=1.
\]
Thus, $Q$ has a regular orbit by item (i).
\end{proof}

\begin{lemma}\label{lemma on cycles}
Let $G$ be a finite group, let $Q=\mathcal{Q}(G,H,f)$, and let $x\in G$. Set $m=|xH^{L_H}|$. Then:
\begin{itemize}
\item[(i)] $|x^f|=m|x^{-1}f^m(x)|$.
\item[(ii)] If $H=Fix(f)$ then $m=|(xf(x^{-1}))^f|$. 
\end{itemize}
\end{lemma}

\begin{proof}

(i) If $n=|x^f|$ then $L_H^n(xH)=f^n(x)H=xH$, so $m$ divides $n$, i.e. $n=mu$ for some integer $u$.

Since $L_H^m(xH)=xH$, we have $f^m(x)=xh$ for some $h\in H$. Therefore, for every $k\geq 0$,
\[
f^{mk}(x)=(f^m)^k(x)=xh^k.
\]
It follows that $u$ is the smallest positive integer such that $h^u=1$. Hence, $u=|h|=|x^{-1}f^m(x)|$.

%
%
%

(ii) We have
$$L_H^n(xH)=f^n(x)H=xH$$
if and only if $x^{-1}f^n(x)\in H$. Since $H=Fix(f)$, this is equivalent to
\begin{equation*}
f^n(xf(x)^{-1})=xf(x)^{-1}.\qedhere
\end{equation*}

\end{proof}

Regular orbits are preserved under lifting along OP-congruences.

\begin{proposition}\label{faithful is enough2}
Let $Q$ be a finite quandle, $a\in Q$ and $\alpha$ be an OP-congruence. If $L_{[a]}$ has a regular orbit then $L_a$ has a regular orbit.
\end{proposition}

\begin{proof}
Let $n=|L_a|$. Since $\alpha$ is an OP-congruence, we have
$|L_a|=|L_{[a]}|=n$. Moreover, $|[x]^{L_{[a]}}|$ divides $|x^{L_a}|$, and
$|x^{L_a}|$ divides $|L_a|=n$. Hence, if
$|[x]^{L_{[a]}}|=n$ for some $x\in Q$, then $|x^{L_a}|=n$, and $L_a$ has a regular orbit witnessed by $x$.
\end{proof}

\begin{corollary}\label{from quandles to groups}
Let $Q=\mathcal{Q}(G,H,f)$ be a finite connected quandle. If $Q$ has a regular orbit then $f$ has a regular orbit.
\end{corollary}

\begin{proof}
The map
$$\phi:Q'=\mathcal{Q}(G,f)\longrightarrow Q,\quad x\mapsto xH$$
is an onto quandle morphism. Moreover, $Q'$ is a cover of the connected quandle $Q$ (see Example \ref{basic ex}(iv)) so $Q\cong Q'/\alpha$ for some OP-congruence $\alpha$. 

According to Proposition \ref{faithful is enough2}, if $L_H$ has a regular orbit then also $L_1=f$ has a regular orbit.
\end{proof}

We can prove the converse implication of Corollary \ref{from quandles to groups} under an additional condition.

\begin{proposition}\label{from groups to quandles}
Let $G$ be a finite group, let $f\in \aut{G}$, let $H\leq Fix(f)$ and let $Q=\mathcal{Q}(G,H,f)$. If
$\gcd(|f|,|H|)=1$, then $|xH^{L_H}|=|x^f|$ for every $x\in G$.
In particular, if $f$ has a regular orbit, then $Q$ has a regular orbit.
\end{proposition}

\begin{proof}
By Lemma \ref{lemma on cycles}(i), we have
\[
|x^f|=|xH^{L_H}|\,t,
\]
where $t$ divides $|H|$, for every $x\in G$. Thus, if
$\gcd(|f|,|H|)=1$, then $|x^f|=|xH^{L_H}|$ for every $x\in G$.
Hence, if $f$ has a regular orbit witnessed by $x$, then $L_H$ has a regular orbit witnessed by $xH$.
\end{proof} 

\begin{corollary} \label{thm:coprime}
Let $Q$ be a finite connected quandle, and let $x\in Q$. If $$\gcd(|L_x|,|\dis(Q)|)=1,$$ then $Q$ has a regular orbit.
\end{corollary}
\begin{proof}
    The quandle $Q$ can be represented as
\[
Q\cong\mathcal{Q}(\dis(Q),\dis(Q)_x,\widehat{L_x}).
\]
Since the orders of $\dis(Q)$ and $\widehat{L_x}$ are coprime, $\widehat{L_x}$ has a regular orbit by Corollary 2 of \cite{Horo}. Thus, we can apply Proposition \ref{from groups to quandles}, since $|\dis(Q)_x|$ and $|\widehat{L_x}|$ are also coprime. It follows that $Q$ has a regular orbit.
\end{proof}

\subsection{Alternative formulations of Hayashi conjecture}
We show that the Hayashi conjecture can be restricted to certain classes of quandles satisfying additional conditions.

%
%


\begin{proposition}\label{HC equivalent}
    The following are equivalent:
    \begin{itemize}
        \item[(i)] the Hayashi conjecture holds for every finite connected quandle.
        \item[(ii)] the Hayashi conjecture holds for every finite connected faithful quandle.
        \item[(iii)] the Hayashi conjecture holds for every finite connected OP-free quandle.
    \end{itemize}
\end{proposition}

\begin{proof}
The implications (i) $\Rightarrow$ (ii) $\Rightarrow$ (iii) are immediate, since every OP-free quandle is faithful.

Let us prove (iii) $\Rightarrow$ (i). Let $Q$ be a finite connected quandle. If $Q$ is not OP-free, then we can factor out a nontrivial OP-congruence $\alpha$. If $Q/\alpha$ has a regular orbit, then so does $Q$ (see Proposition \ref{faithful is enough2}). If $Q/\alpha$ is OP-free, we are done; otherwise, we can repeat the process. Since $Q$ is finite, after finitely many steps we obtain an OP-free quandle $Q'$ (simple quandles are OP-free). By hypothesis, $Q'$ has a regular orbit, and hence so does $Q$, since $Q'$ is obtained from $Q$ by factoring out only OP-congruences.
\end{proof}

The class of superconnected quandles is related to Malt'sev conditions and includes finite latin quandles (see \cite{Maltsev_paper}). For this class, we can reduce the conjecture to $3$-generated quandles.

\begin{proposition}\label{equivalent HC}
    The following are equivalent.
    \begin{itemize}
        \item[(i)] The Hayashi conjecture holds for every finite superconnected quandle.
        \item[(ii)] The Hayashi conjecture holds for every $3$-generated finite superconnected quandle.
    \end{itemize}
\end{proposition}

\begin{proof}
(i) $\Rightarrow$ (ii) This implication is immediate.

(ii) $\Rightarrow$ (i) Let us proceed by induction on the number of generators. Assume that $Q=\sg(x_1,\ldots,x_n)$. By Lemma \ref{cycles and generators},
\[
|L_{x_1}|=\lcm\setof{|x_i^{L_{x_1}}|}{i=1,\ldots,n}.
\]
The quandle $Q'=\sg(x_1,\ldots,x_{n-1})$ is superconnected. By the induction hypothesis, there exists $y\in Q'$ such that
\[
|y^{L_{x_1}}|=|L_{x_1}\rvert_{Q'}|
=\lcm\setof{|x_i^{L_{x_1}}|}{i=1,\ldots,n-1}.
\]
Now consider the quandle $Q''=\sg(x_1,y,x_n)$, which is superconnected and $3$-generated. We have
\[
\begin{aligned}
|L_{x_1}|_{Q''}|
&=\lcm\{|y^{L_{x_1}}|,|x_n^{L_{x_1}}|\}=\lcm\{|x_i^{L_{x_1}}|:i=1,\ldots,n\}=|L_{x_1}|.
\end{aligned}
\]
By the induction hypothesis in the case of $3$-generated superconnected quandles, there exists $z\in Q''$ such that $
|z^{L_{x_1}}|=|L_{x_1}|_{Q''}|=|L_{x_1}|_Q$. Thus, $Q$ has a regular orbit.
\end{proof}
The proof above actually applies to any class of connected quandles that is closed under taking subquandles.




We can also formulate the Hayashi conjecture in purely group-theoretic terms.

\begin{lemma}\label{regular for conj}

Let $G$ be a group generated by a conjugacy class $\mathcal{C}$ and suppose that $Z(G)=1$. The following are equivalent:
    \begin{itemize}
\item[(i)] $Q=\conj(\mathcal{C})$ has a regular orbit.        \item[(ii)] There exists $x,y\in \mathcal{C}$ such that $\langle x\rangle \cap C_G(y)=1$. 
    \end{itemize}
\end{lemma}
\begin{proof}
Note that, in $Q$, we have
\[
L_x^m(y)=x^m y x^{-m}
\]
for every $x,y\in\mathcal{C}$ and $m\in\mathbb{N}$. Thus, $L_x^m(y)=y$ if and only if $x^m\in C_G(y)$. In particular, since $Z(G)=1$, we have $|x|=|\widehat{x}|=|L_x|$.

(i) $\Rightarrow$ (ii) Suppose that $L_x$ has a regular orbit witnessed by $y$. Then
\[
\langle x\rangle\cap C_G(y)
=\langle x^{|L_x|}\rangle
=\langle 1\rangle.
\]


(ii) $\Rightarrow$ (i) Let $x,y\in\mathcal{C}$ be such that
$\langle x\rangle\cap C_G(y)=1$, and suppose that $L_x^m(y)=y$.
Then $x^m\in C_G(y)$, and hence $x^m=1$. It follows that
$|x|=|\widehat{x}|=|L_x|$ divides $m$. Therefore, $y$ is a witness of a regular orbit of $L_x$.
%
\end{proof}

\begin{proposition}
\label{GT Hayashi}
The following are equivalent:
\begin{itemize}
    \item[(i)] the Hayashi conjecture holds for every finite connected quandle.
    \item[(ii)] For every finite group $G$ generated by a conjugacy class
    $\mathcal{C}$ and satisfying $Z(G)=1$, there exist
    $x,y\in\mathcal{C}$ such that
    \[
    \langle x\rangle\cap C_G(y)=1.
    \]
    
\end{itemize}

\begin{proof}

(i) $\Rightarrow$ (ii) Let $Q=\conj(\mathcal{C})$. The orbit of any element $x\in Q$ under the inner automorphism group is its conjugacy class in $G$. Since $G$ is generated by $\mathcal{C}$, we have
\[
\lmlt(Q)=\langle\widehat{y}\mid y\in\mathcal{C}\rangle=Inn(G).
\]
Thus, $Q$ is connected, and (ii) follows from Lemma \ref{regular for conj}.



(ii) $\Rightarrow$ (i) Let $Q$ be a finite connected quandle, and set
$\mathcal{C}=\setof{L_x}{x\in Q}$. By Proposition \ref{HC equivalent}, we may assume that $Q$ is faithful. Then
\[
Q\cong\conj(\mathcal{C}),
\]
and $G=\lmlt(Q)$ is generated by the conjugacy class $\mathcal{C}$ and satisfies $Z(G)=1$ (see \cite[Remark 1.12]{AG}). Hence, by Lemma \ref{regular for conj}, $Q$ has a regular orbit.
%
\end{proof}

\end{proposition}

If the Hayashi conjecture holds, then we obtain the following consequence in group theory, concerning the regular orbits of automorphisms of groups.

\begin{proposition}
Assume that the Hayashi conjecture holds for every finite connected quandle. Let $G$ be a finite group, and let $f\in\aut{G}$ be such that $[G,f]=G$. Then $f$ has a regular orbit witnessed by $xf(x)^{-1}$ for some $x\in G$.
%
\end{proposition}

\begin{proof}
Since $[G,f]=G$, the quandle $Q=\mathcal{Q}(G,Fix(f),f)$ is connected (see \cite[Lemma 3.11]{GiuThe}). Let $H=Fix(f)$. By Lemma \ref{lemma on cycles}, we have
\[
|xH^{L_H}|=m
\quad\Longleftrightarrow\quad
|(xf(x)^{-1})^f|=m.
\]
Therefore, the statement follows.
\end{proof}

\section{Positive examples}

We now present some special cases in which the Hayashi conjecture holds. The first result is a direct consequence of Lemma \ref{cycles and generators}.

\begin{corollary}
\label{HC on 2 gen}
Let $Q$ be a quandle and let $x,y\in Q$. If
$Q=\sg(Fix(L_x),y)$, then $L_x$ has a regular orbit witnessed by $y$.
In particular, if $Q=\sg(x,y)$, then $L_x$ has a regular orbit witnessed by $y$.
\end{corollary}

\begin{proof}By Lemma \ref{cycles and generators}, we have
\[
|L_x|=\lcm\setof{|y^{L_x}|,|z^{L_x}|}{z\in Fix(L_x)}
=|y^{L_x}|,
\]
since $|z^{L_x}|=1$ for every $z\in Fix(L_x)$. The second statement follows since $x\in Fix(L_x)$.
\end{proof}

The following results are immediate consequences of Propositions \ref{minor Hayashi} and \ref{Q_pqr}. The first result is analogous to a well-known theorem for groups (see \cite[Theorem 3.2]{Bors}).

\begin{theorem}\label{cor pq}
Let $Q$ be a finite connected quandle and $a\in Q$. 
\begin{itemize}
    \item[(i)] If $|L_a|={p_1}^{k_1} p_2^{k_2}$ for two distinct primes $p_1,p_2$ then $Q$ has a regular orbit.
   \item[(ii)] If $Q$ is latin  and $|L_a|=p_1^{k_1} p_2^{k_2} p_3^{k_3}$ for three distinct odd primes $p_1,p_2,p_3$ then $Q$ has a regular orbit.
\end{itemize}

\end{theorem}

\begin{proof}
Both statements follow from the fact that $Q$ has a regular orbit if and only if
$Q[1,\ldots,n]\neq\emptyset$, where
$|L_a|=p_1^{k_1}\cdots p_n^{k_n}$. Indeed, under the assumptions of (i), we can apply Proposition \ref{minor Hayashi}, whereas under the assumptions of (ii), we can apply Proposition \ref{Q_pqr}.
%
%
%
\end{proof}

\begin{proposition}
Let $Q$ be a finite connected quandle. If $\max(p_Q)$ is a power of a prime, then
$|L_x|=\max(p_Q)$ for every $x\in Q$, and $Q$ has a regular orbit.
\end{proposition}

\begin{proof}
Let $p$ be a prime such that $p^n=\max(p_Q)$, and let
$v_p(|L_a|)=r$. Since $|L_a|=\lcm(p_Q)$, we have
$p^n\leq p^r$, and hence $n\leq r$. Suppose that
$v_q(|L_a|)=t$ for some prime $q\neq p$. By Proposition
\ref{minor Hayashi}, there exists $x\in Q$ such that
$p^rq^t$ divides $ |x^{L_a}|$. Therefore,
\[
p^rq^t\leq |x^{L_a}|\leq\max(p_Q)=p^n.
\]
It follows that $p^{r-n}q^t\leq 1$. Thus, $r=n$ and $t=0$.
Consequently, $|L_a|=p^n$, and $Q$ has a regular orbit.
\end{proof}

We can also establish the conjecture for quandles satisfying certain structural properties. In particular, we can prove it for locally strictly simple quandles.

\begin{lemma}\label{generators for non strict}
    Let $Q$ be a finite connected quandle, and let $\alpha$ be a congruence whose blocks are strictly simple subquandles. If $\alpha$ is not an OP-congruence and $Q/\alpha$ is $n$-generated, then $Q$ is $n$-generated.
\end{lemma}

\begin{proof}
Let $Q/\alpha=\sg([x_1],\ldots,[x_n])$. By Proposition
\ref{generators modulo lambda}(i), $Q$ is generated by
$x_1,\ldots,x_n$ together with the elements of any block of $\alpha$.
Since every block is a strictly simple quandle, it is generated by any
two distinct elements. Thus, we can choose $i_0\in\{1,\ldots,n\}$ and an element
$y\neq x_{i_0}$ with $y\,\alpha\,x_{i_0}$, such that
\[
Q=\sg(x_1,\ldots,x_n,y).
\]
By Lemma \ref{cycles and generators}, it follows that
\[
|L_a|=\lcm\{|x_1^{L_a}|,\ldots,|x_n^{L_a}|,|y^{L_a}|\}.
\]
Suppose that
\[
|x_i^{L_{x_1}}|=|[x_i]^{L_{[x_1]}}|
\quad\text{and}\quad
|y^{L_{x_1}}|=|[y]^{L_{[x_1]}}|
\]
for every $i\in\{1,\ldots,n\}$. Then $|L_{x_1}|=|L_{[x_1]}|$, and hence $\alpha$ is an
OP-congruence. This contradicts the hypothesis.
Therefore, at least one of the following holds: there exist an index $j$ such that 
\[
L_{x_1}^{t}(x_j)=z_j\neq x_j,
\qquad
t=|[x_j]^{L_{[x_1]}}|,
\]
or
\[
L_{x_1}^{u}(y)=w\neq y,
\qquad
u=|[y]^{L_{[x_1]}}|.
\]
In the first case, $z_j\in\sg(x_1,x_j)$  (see Lemma \ref{SG}) and $z_j\,\alpha\,x_j$.
Thus, $\sg(x_1,\ldots,x_n,z_j)=Q$ as the quandle is generated by the set $\{x_1,\ldots,x_n\}$ together with a set of generator of the block of $x_j$ (in this case $x_j,z_j$). So we have that $Q=\sg(x_1,\ldots,x_n)$.

In the last case, $w\in\sg(x_1,y)$  (see Lemma \ref{SG}) and $w\,\alpha\,y$.
Thus, $\sg(x_1,\ldots,x_n,y,w)=Q$ as the quandle is generated by the set $\{x_1,\ldots,x_n\}\setminus\{x_{i_0}\}$ together with a set of generator of the block of $y$ (in this case $y,w$). So we have that $Q=\sg(x_1,\ldots,x_n,y)\setminus \{x_{i_0}\}$.
\end{proof}

\begin{proposition}\label{strictly simple}
Let $Q$ be a connected quandle and $\alpha$ be its congruence. If $Q/\alpha$ is $2$-generated and the blocks of $\alpha$ are strictly simple subquandles then $Q$ has a regular orbit.
\end{proposition}

\begin{proof}
The quandle $Q/\alpha$ is $2$-generated and so it has a regular orbit by Corollary \ref{HC on 2 gen}. If $\alpha$ is an OP-congruence we are done by Proposition \ref{faithful is enough2}. Otherwise, $Q$ is also $2$-generated according to Lemma \ref{generators for non strict}. Hence $Q$ has also a regular orbit (again using Corollary \ref{HC on 2 gen}).
\end{proof}


\begin{proposition}\label{strictly simple2}
Connected locally strictly simple quandles have a regular orbit.
\end{proposition}

\begin{proof}
Let $Q$ be a connected locally strictly simple quandle. If $Q$ is simple,  then $Q=\sg(Fix(L_x),y)$ for some $x,y\in Q$ according to Lemma \ref{on simple LSS}. Then $Q$ has a regular orbit by Corollary \ref{HC on 2 gen}.

Otherwise, let $\alpha$ be a proper congruence of $Q$.  According to \cite[Proposition 2.4]{LSS} the factor $Q/\alpha$ and the blocks of $\alpha$ are strictly simple quandles. In particular, $Q/\alpha$ is $2$-generated. Hence we can apply Proposition \ref{strictly simple} and $Q$ has a regular orbit.
%
\end{proof}

As shown in \cite{LSS}, non-simple connected quandles of size $pq$ and latin quandles of size $4p$ where $p,q$ are primes are locally strictly simple and so Proposition \ref{strictly simple2} applies to them.

We now present an alternative proof of the main results of \cite{Kaya}, showing that quandles whose left multiplication group acts primitively have a regular orbit. Such quandles are called {\it primitive}, and they are simple.


We can also determine the orbit lengths of left multiplication maps in quandles whose automorphism group acts primitively. This class includes primitive quandles.


Let $n\in\mathbb{Z}$ and let $Q$ be a left quasigroup. We define the
\emph{$n$-folded structure} $Q_n=(Q,\{*_n,\backslash_n\})$, where
\[
x*_n y=L_x^n(y)
\qquad\text{and}\qquad
x\backslash_n y=L_x^{-n}(y)
\]
for every $x,y\in Q$. Note that $Q_n$ is also a left quasigroup.

\begin{lemma}\label{aut primitive}
Let $Q$ be a connected quandle such that $\aut{Q}$ is primitive on $Q$ and $x\in Q$. 
Then $Q_n$ is faithful for every $n\in \mathbb{N}$ such that $|L_x|$ does not divide $n$. 
\end{lemma}

\begin{proof}
The Cayley kernel of $Q_n$ is the equivalence relation defined as $$x\,\lambda_{Q_n}\, y \text{\, if and only if \,} L_x^n=L_y=n.$$ 
The relation $\lambda_{Q_n}$ is invariant under the action of $\aut{Q}$. Indeed if $x\,\lambda_{Q_n}\, y$ i.e. $L_x^n=L_y^n$ then 
\[
   L_{h(x)}^n= h L_x^n h^{-1}=h L_y^n h^{-1} =L_{h(y)}^n,
\]
i.e. $h(x)\, \lambda_{Q_n}\, h(y)$ for every $h\in \aut{Q}$. 
Since $\aut{Q}$ acts primitively on $Q$, we have
$\lambda_{Q_n}\in\{0_Q,1_Q\}$.


If $\lambda_{Q_n}=1_Q$ then $L_x^n=1$, and so $|L_x|$ divides $n$. Then $\lambda_{Q_n}=0_Q$, i.e $\lambda_{Q_n}=0_Q$ and so $Q_n$ is faithful. 
\end{proof}

We now show that every quandle whose automorphism group acts primitively has a regular orbit.

\begin{proposition}\label{theo primitive}
   Let $Q$ be a finite connected quandle. If $\aut{Q}$ acts primitively on $Q$, then
\[
|x^{L_a}|\in\{1,|L_a|\}
\]
for every $a,x\in Q$.
\end{proposition}

\begin{proof}
Let $y\in Q$. Clearly, $|y^{L_x}|$ divides $|L_x|$. Suppose that
$|y^{L_x}|=m$ for some integer $m$ with $0<m<|L_x|$. Equivalently,
$L_x^m(y)=y$. By Lemma \ref{centralizers}(i), we have
$L_x^m=L_{yx}^m$, and hence $x\,\lambda_{Q_m}\,yx$.
By Lemma \ref{aut primitive}, $Q_m$ is faithful. Therefore, $yx=x$.
It follows that
\[
L_x=L_{yx}=L_yL_xL_y^{-1},
\]
so $L_x$ and $L_y$ commute. Consequently,
\[
L_{xy}=L_xL_yL_x^{-1}=L_y.
\]
Since $Q$ is faithful as well, we obtain
$xy=L_x(y)=y$. Thus, either $m=1$ or $m=|L_x|$.
\end{proof}

\begin{theorem}
Finite connected primitive quandles have a regular orbit.
\end{theorem}

\begin{proof}
Let $Q$ be a finite connected primitive quandle. Then $\aut{Q}$ acts primitively on $Q$. Since $Q$ is connected and has more than one element, it has a nontrivial orbit under the action of $L_a$ for every $a\in Q$. By Proposition \ref{theo primitive}, every such nontrivial orbit has length $|L_a|$, and is therefore regular.
%
\end{proof}

%
%
%

\section{Nilpotent quandles}\label{nilpotent}
\subsection{Commutator theory and central extensions}

Commutator theory for general algebras, together with the related concepts of abelianness and nilpotence, was developed in \cite{Smith} and \cite{comm}. This theory was subsequently specialized to the class of racks and quandles in \cite{CP}. For quandles, being nilpotent
is equivalent to having nilpotent displacement group \cite{CP}. So, for the rest of the paper, we use such
characterization as the definition. As for groups, connected quandles of order a power of a prime $p$ are
nilpotent \cite{CP} and their displacement groups are $p$-groups. Finite simple nilpotent quandles are strictly simple latin quandles and hence are affine over elementary abelian groups (see \cite[Section 4.1]{Principal}). In particular, every finite simple nilpotent quandle is isomorphic to
$\aff(\Z_p^n,f)$, where $f$ has no nontrivial proper invariant subgroups and $|f|$ is coprime to $p$. Indeed, $\langle f\rangle$ embeds into a cyclic group of order $p^n-1$.

For quandles, the centrality of congruences is characterized in terms of the relative displacement group. In this paper, we use this characterization as the definition of a central congruence. Let $Q$ be a quandle and let $\alpha\in Con(Q)$. We say that $\alpha$ is {\it central} if and only if $\dis_\alpha$ is a central subgroup of $\dis(Q)$ and
\[
\dis(Q)_x=\dis(Q)_y
\]
for every $x,y\in Q$ such that $x\,\alpha\,y$ (see \cite[Theorem 1.1]{CP}).

As in the case of groups, we define the {\it center} of a quandle $Q$ as its largest central congruence. We denote it by $\zeta_Q$. This congruence is related to the center of the displacement group of $Q$.

\begin{lemma}\label{around the center}
    Let $Q$ be a finite faithful connected quandle, $x\in Q$, $G=\dis(Q)$ and $f=\widehat{L_x}$. Then
    \begin{itemize}
        \item[(i)] $\zeta_Q=\mathcal{O}_{Z(G)}$;
        \item[(ii)] $\dis^{\zeta_Q}\cong Z(G)\times (\dis^{\zeta_Q})_x$.  

        \item[(iii)] The maps
\[
\mathcal{Q}(G/Z(G),f_{Z(G)})
\longrightarrow
\mathcal{Q}(G/\dis^{\zeta_Q},f_{\dis^{\zeta_Q}})
\longrightarrow Q/\zeta_Q,
\]
defined by
\[
hZ(G)\longmapsto h\dis^{\zeta_Q}
\longmapsto [h(x)]_{\zeta_Q},
\]
are quandle covering maps. In particular, $
|f_{Z(G)}|=|L_{[x]_{\zeta_Q}}|$.

    \end{itemize}
\end{lemma}

\begin{proof}
We can represent $Q$ as $\mathcal{Q}(G,H,f)$, where $H=\dis(Q)_x$. Recall that $\dis(Q)_x=Fix(f)$. Hence,
\[
Q\cong\mathcal{Q}(G,Fix(f),f).
\]
(i) By \cite[Corollary 5.1]{CP} and \cite[Corollary 4.5]{Nilpotent}, the center of $Q$ coincides with $\mathcal{O}_{\dis_{\zeta_Q}}$, and $\dis_{\zeta_Q}$ is a central subgroup of $G$. Hence, since $\dis_{\zeta_Q}\leq Z(G)$, we have
$\zeta_Q\leq\mathcal{O}_{Z(G)}$. On the other hand,
$\mathcal{O}_{Z(G)}$ is a central congruence of $Q$ (see \cite[Lemma 5.12]{CP}), and therefore
$\mathcal{O}_{Z(G)}\leq\zeta_Q$.

(ii) By \cite[Corollary 4.5]{Nilpotent}, we have
\[
\dis^{\zeta_Q}\cong\dis_{\zeta_Q}\times(\dis^{\zeta_Q})_x.
\]
The subgroup $\dis_{\zeta_Q}$ is central. Moreover, $Z(G)$ is a central subgroup of the transitive group $G$, and is therefore semiregular. Indeed, if $z\in Z(G)$ and $z(x)=x$, then
\[
z(h(x))=h(z(x))=h(x)
\]
for every $h\in G$. Thus, $z$ fixes the entire orbit of $x$ under $G$, which is $Q$, and hence $z=1$. Therefore, $Z(G)_x=1$ and
\[
|Z(G)|=|x^{Z(G)}|=|x^{\dis_{\zeta_Q}}|.
\]
Since $\dis_{\zeta_Q}\leq Z(G)$ and the two groups have the same order, we obtain
\[
Z(G)=\dis_{\zeta_Q}.
\]

    (iii) The maps
\begin{equation*}
    \mathcal{Q}(G,f)\longrightarrow \mathcal{Q}(G/Z(G),f_{Z(G)})\overset{g}{\longrightarrow} \mathcal{Q}(G/\dis^{\zeta_Q},f_{\dis^{\zeta_Q}})\overset{g'}{\longrightarrow} Q/\zeta_Q
\end{equation*}
defined as
\begin{equation*}
    h\mapsto hZ(G)\overset{g}{\mapsto} h\dis^{\zeta_Q}\overset{g'}{\mapsto} [h(x)]_{\zeta_Q}
\end{equation*}
are surjective quandle homomorphisms, and $g$ and $g'$ are covering maps between connected quandles. Indeed, $\mathcal{Q}(G,f)$ is connected (see Proposition 4.2 of \cite{covering_paper}). Hence, its homomorphic images
$\mathcal{Q}(G/Z(G),f_{Z(G)})$ and
$\mathcal{Q}(G/\dis^{\zeta_Q},f_{\dis^{\zeta_Q}})$ are connected as well.

Moreover, by item (ii), every $t\in\dis^{\zeta_Q}$ can be written as
$t=zh$, where $z\in Z(G)$ and $h\in Fix(f)$. Thus, if
$x\dis^{\zeta_Q}=y\dis^{\zeta_Q}$, then $y=xzh$ for some
$z\in Z(G)$ and $h\in Fix(f)$. Therefore, for every $u\in G$,
\[
\begin{aligned}
yZ(G)*uZ(G)
&=xzhf(h^{-1}z^{-1}x^{-1}u)Z(G)=xf(x^{-1}u)Z(G)=xZ(G)*uZ(G).
\end{aligned}
\]
for every $u\in G$ and so $L_{xZ(G)}=L_{yZ(G)}$. Hence $g$ is a covering map. 

Let $K=G/\dis^{\zeta_Q}\cong \dis(Q/\zeta_Q)$, $f'=\widehat{L_{[x]_{\zeta_Q}}}=f_{\dis^{\zeta_Q}}$ and $K'=\dis(Q/\zeta(Q))_{[x]_{\zeta_Q}}$. According to \cite[Lemma 1.4]{GB} we can represent the factor quandle $Q/\zeta_Q$ as $\mathcal{Q}(K,K',f')$ and so $$g':\mathcal{Q}(K,f')\longrightarrow \mathcal{Q}(K,H',f)\cong Q/\zeta_Q,\quad x\mapsto xH'$$
is a covering map according to Example \ref{basic ex}(iv).



(iv) According to item (ii) $Fix(f)\cap Z(G)=Z(G)_x=1$. So the map
\begin{equation*}
    G\longrightarrow G/Fix(f)\times G/Z(G),\quad x\mapsto (xFix(f),xZ(G))
\end{equation*}
is an injective quandle homomorphism from $\mathcal{Q}(G,f)$ to $\mathcal{Q}(G,Fix(f),f)\times \mathcal{Q}(G/Z(G),f_{Z(G)})\cong Q\times \mathcal{Q}(G/Z(G),f_{Z(G)})$.
\end{proof}

We now introduce a construction that can be used to build every finite connected nilpotent quandle, as we will see below.

Let $Q$ be a left quasigroup, let $A$ be an abelian group, let
$\alpha\in\aut{A}$, and let $\theta:Q\times Q\longrightarrow A$.
The \emph{central extension} of $Q$ by $A$, determined by $\alpha$
and $\theta$, is the left quasigroup $E=Q\times_{\alpha,\theta}A$
defined on $Q\times A$ by
for every $x,y\in Q$ and $a,b\in A$. In particular, $E$ is a quandle if and only if $Q$ is a quandle and the following identities hold:
\begin{align*}
 \alpha(\theta_{y,z})+\theta_{x,y*z} & = \alpha(\theta_{x,z})+(1-\alpha)(\theta_{x,y})+\theta_{x*y,x*z},\\
\theta_{x,x}&=0,
\end{align*}
holds for every $x,y,z\in Q$. Note that the canonical map
\[
\pi:Q\times A\longrightarrow Q,
\qquad
(x,a)\longmapsto x,
\]
is a quandle homomorphism with central kernel, and the blocks of its kernel are isomorphic to $\aff(A,\alpha)$ (see \cite[Section 7]{CP}).

For every $x,y\in Q$ and $n\in\mathbb{N}$, define $$\Theta_{x,y,n}=\sum_{j=0}^{n-1}\alpha^j(\theta_{x,L_x^{n-1-j}(y)}).$$
A straightforward induction shows that
\begin{align}\label{* for extension}
L_{(x,a)}^n(y,b)&=(L_x^n(y),(1-\alpha^n)(a)+\alpha^n(b)+\Theta_{x,y,n})
\end{align}
for every $x,y\in Q$ and $a,b\in A$. 









Central extensions can be used to construct finite nilpotent quandles.

\begin{theorem}\label{extension}
Let $Q$ be a finite nilpotent connected quandle. Then $Q$ can be obtained by a chain of central extensions.
\end{theorem}

\begin{proof}
We proceed by induction on the order of $Q$. If $|Q|=1$, there is nothing to prove. Suppose that $|Q|>1$. If $\dis(Q)$ is abelian (for instance, if $Q$ is a simple nilpotent quandle), then $Q$ is affine and hence is a central extension of the one-element quandle. We may therefore assume that $\dis(Q)$ is nonabelian. In particular, $Z(\dis(Q))$ is a proper subgroup of $\dis(Q)$. Let
\[
\alpha=\mathcal{O}_{Z(\dis(Q))}.
\]
By induction on the order, $Q/\alpha$ is obtained by a chain of central extensions. According to \cite[Proposition 7.8]{CP} $Q$ is a central extension of $Q/\alpha$.
Thus $Q$ is obtained by a chain of central extensions.
\end{proof}

We now examine minimal congruences of finite connected nilpotent quandles.
\begin{lemma}\label{minimal central}
Let $Q$ be a finite connected nilpotent quandle and let $\beta$ be a minimal congruence of $Q$. Then one of the following holds:
\begin{itemize}
    \item[(i)] $\beta\leq \lambda_Q$;
    \item[(ii)] $\beta$ is central, and
\[
Q\cong Q/\beta\times_{\alpha,\theta}\Z_p^n
\]
for some prime $p$ and some $n\in\mathbb{N}$. Moreover, $
[x]_\beta\cong\aff(\Z_p^n,\alpha)
$ is a strictly simple latin quandle for every $x\in Q$.
\end{itemize}
\end{lemma}

\begin{proof}

Let $\gamma=\mathcal{O}_{\dis_\beta}\leq\beta$. Since $\beta$ is minimal, either $\gamma=0_Q$ or $\gamma=\beta$. If $\gamma=0_Q$, then $\dis_\beta=1$, and hence $\beta\leq\lambda_Q$, since $L_xL_y^{-1}=1$ for every $x,y\in Q$ with $x\,\beta\,y$. If $\dis_\beta\neq1$, then
\[
H=\dis_\beta\cap Z(\dis(Q))\neq1,
\]
since $\dis(Q)$ is nilpotent and $\dis_\beta$ is a nontrivial normal subgroup of $\dis(Q)$. Set $\delta=\mathcal{O}_H$. Then $\delta\neq0_Q$ and $\delta\leq\beta$. By the minimality of $\beta$, we obtain $\delta=\beta$. Moreover, $Q$ is a central extension of $Q/\beta$ by Proposition 7.8 of \cite{CP}, and the blocks of $\beta$ are affine; that is,
\[
[x]_\beta\cong\aff(A,\alpha)
\]
for some abelian group $A$ and some $\alpha\in\aut{A}$.

According to \cite[Lemma 3.5]{Galois}, every $\alpha$-invariant subgroup of $A$ gives rise to a congruence contained in $\beta$. Since $\beta$ is minimal, $\alpha$ has no nontrivial proper invariant subgroups. The subgroup $(1-\alpha)(A)$ is $\alpha$-invariant. If $(1-\alpha)(A)=0$, that is, if $\alpha=1$, then $\beta\leq\lambda_Q$. If $(1-\alpha)(A)=A$, then $[x]_\beta$ is latin. Hence, $[x]_\beta$ is a strictly simple latin quandle, and therefore $[x]_\beta\cong\aff(\mathbb{Z}_p^n,\alpha)$.
\end{proof}

We can explicitly calculate the lengths of the orbits of left multiplication maps in central extensions.

\begin{lemma}\label{orbits for minimal 2}
Let $E=Q\times_{\alpha,\theta}\mathbb{Z}_p^n$, where $p$ is a prime, $\aff(\mathbb{Z}_p^n,\alpha)$ is strictly simple, and let $x,y\in Q$ and $a\in\mathbb{Z}_p^n$. Then:
\begin{itemize}
 \item[(i)] If $\lcm(|\alpha|,|y^{L_x}|)$ divides $ t$, then
\[
\Theta_{x,y,nt}=n\Theta_{x,y,t}
\]
for every $n\in\mathbb{N}$.
    \item[(ii)]
 Let $s=|y^{L_x}|$.     
    

\begin{equation*}
|(y,a)^{L_{(x,0)}}|=
\begin{cases}
s\,|\Theta_{x,y,s}|, &
\text{if }\alpha^s=1,\\[2mm]
s, &
\text{if }\alpha^s\neq1
\text{ and }a=(1-\alpha^s)^{-1}(\Theta_{x,y,s}),\\[2mm]
\lcm(s,|\alpha|), &
\text{if }\alpha^s\neq1
\text{ and }a\neq(1-\alpha^s)^{-1}(\Theta_{x,y,s}).
\end{cases}
\end{equation*}
    
\item[(iii)]  $|L_{(x,0)}|=\lcm\{|L_x|,|\alpha|\}p^k$ for $k=0,1$.  
\end{itemize}  
\end{lemma}
\begin{proof}
By \eqref{* for extension}, we have
\[
L_{(x,0)}^m(y,a)
=
\bigl(L_x^m(y),\alpha^m(a)+\Theta_{x,y,m}\bigr).
\]
Thus, if $m=|(y,a)^{L_{(x,0)}}|$, then $L_x^m(y)=y$. In other words,
$s=|y^{L_x}|$ divides $|(y,a)^{L_{(x,0)}}|$ for every
$a\in\mathbb{Z}_p^n$.

(i)     Note that
    \begin{align*}
\Theta_{x,y,nt} &=        \sum_{j=0}^{nt-1}\alpha^j(\theta_{x,L_x^{nt-1-j}(y)})=\sum_{j=0}^{nt-1}\alpha^j(\theta_{x,L_x^{-1-j}(y)})\\
&=\sum_{k=0}^{n-1}\sum_{j=0}^{t-1}\alpha^{j+kt}(\theta_{x,L_x^{-1-j-kt}(y)})=\sum_{k=0}^{n-1}\sum_{j=0}^{t-1}\alpha^{j}(\theta_{x,L_x^{t-1-j}(y)})
\\
&=n\sum_{j=0}^{t-1}\alpha^{j}(\theta_{x,L_x^{t-1-j}(y)}) =n\Theta_{x,y,t}.
    \end{align*}

(ii) If $\alpha^s=1$, then $|\alpha|$ divides $ s$. By item (i), we therefore have
\begin{align*}
L_{(x,0)}^{su}(y,a)&=(y,a+\Theta_{x,y,su})=(y,a+u\Theta_{x,y,s}).    
\end{align*}
Thus, $|(y,a)^{L_{(x,0)}}|=s|\Theta_{x,y,s}|$

 Assume that $\alpha^s\neq1$. Then $\ker{1-\alpha^s}$ is a subquandle of $[x]$. Since $\aff(\mathbb{Z}_p^n,\alpha)$ is strictly simple, this kernel is either $0$ or equal to $\mathbb{Z}_p^n$. In the second case, so under our assumption we must have $\ker{1-\alpha^s}=0$. Thus, $1-\alpha^s$ is injective and, since $\mathbb{Z}_p^n$ is finite, it is invertible.
 
  Therefore we can prove by induction on $u$ that 
\begin{align*}
L_{(x,0)}^{su}(y,a)&=(y,(1-\alpha^{su})(1-\alpha^s)^{-1}(\Theta_{x,y,s})+\alpha^{su}(a))\end{align*}
 for every $a\in \Z_p^n$ and $u\in \mathbb{N}$. Hence $L_{(x,0)}^{su}(y,a)=(y,a)$ if and only if
 $$(1-\alpha^{su})(a-(1-\alpha^s)^{-1}(\Theta_{x,y,s}))=0.$$
So, if $a=(1-\alpha^s)^{-1}(\Theta_{x,y,s})$ then $L_{(x,0)}^s(y,a)=(y,a)$. Otherwise $1-\alpha^{su}=0$, so $|\alpha|$ divides $su$ and $|(y,a)^{L_{(x,0)}}|=\lcm\{|\alpha|,s\}$ accordingly. 
%

(iii) This follows from (ii), since
\[
|L_{(x,0)}|
=
\lcm\setof{|(y,a)^{L_{(x,0)}}|}{(y,a)\in E},
\]
and the order of $\Theta_{x,y,m}$ is either $1$ or $p$.
\end{proof}

\subsection{Hayashi conjecture for nilpotent quandles}

In this section, we prove the Hayashi conjecture for finite connected nilpotent quandles. We first reduce the problem to quandles whose cardinality is a prime power.

\begin{lemma}\label{direct product}
   Let $Q_1,Q_2$ be quandles, and let $Q=Q_1\times Q_2$. Then
\[
|(x,y)^{L_{(a,b)}}|
=\lcm\{|x^{L_a}|,|y^{L_b}|\}
\]
for every $(x,y),(a,b)\in Q$. In particular, $|L_{(a,b)}|=\lcm(|L_a|,|L_b|)$ for every $(a,b)\in Q$. Moreover, if $Q_1$ and $Q_2$ have regular orbits, then so does $Q$.
\end{lemma}

\begin{proof}
Note that
\[
L_{(a,b)}^m(x,y)=(L_a^m(x),L_b^m(y)).
\]
The statement follows immediately.
\end{proof}

\begin{proposition}\label{HC prime power}
    The following are equivalent.
    \begin{itemize}
        \item[(i)] The Hayashi conjecture holds for finite nilpotent connected quandles.
        \item[(ii)] The Hayashi conjecture holds for finite connected quandles of size a power of a prime. 
    \end{itemize}
\end{proposition}

\begin{proof}
 (i) $\Rightarrow$ (ii) Every finite connected quandle of prime power order is nilpotent (see \cite{CP}).

(ii) $\Rightarrow$ (i) Let $Q$ be a finite connected nilpotent quandle. By Proposition \ref{HC equivalent}, we may assume that $Q$ is faithful. Then $Q$ is a direct product of finite connected quandles of prime power order (see \cite[Theorem 1.4]{CP}). By hypothesis, each of these factors has a regular orbit. Therefore, by Lemma \ref{direct product}, $Q$ has a regular orbit.
\end{proof}

The property of having a regular orbit is inherited by central extensions, under some further assumption.

\begin{proposition}\label{orbits for minimal 3}
   Let $E=Q\times_{\alpha,\theta}\mathbb{Z}_p^n$, where $p$ is a prime and $\aff(\mathbb{Z}_p^n,\alpha)$ is strictly simple. If $Q$ has a regular orbit and
\[
v_p(|L_{(x,0)}|)=v_p(|L_x|),
\]
then $E$ has a regular orbit.
\end{proposition}

\begin{proof}
By Lemma \ref{orbits for minimal 2}, the order of $L_{(x,0)}$ is
\[
|L_{(x,0)}|=\lcm(|L_x|,|\alpha|)\,p^k
\]
for some $k\in\{0,1\}$. Moreover, 
\begin{equation}\label{a}
|(y,a)^{L_{(x,0)}}|=\begin{cases}
s\,|\Theta_{x,y,s}|, &
\text{if }\alpha^s=1,\\[2mm]
s, &
\text{if }\alpha^s\neq1
\text{ and }a=(1-\alpha^s)^{-1}(\Theta_{x,y,s}),\\[2mm]
\lcm(s,|\alpha|), &
\text{if }\alpha^s\neq1
\text{ and }a\neq(1-\alpha^s)^{-1}(\Theta_{x,y,s}).
\end{cases}
\end{equation}
Since $v_p(|L_x|)=v_p(|L_{(x,0)}|)$, we have $k=0$. Let $y\in Q$ be such that
$|y^{L_x}|=|L_x|$. If $\alpha^{|L_x|}=1$, then
$|L_{(x,0)}|=|L_x|$, and hence $(y,0)$ is a witness of a regular orbit. Otherwise, if $\alpha^{|L_x|}\neq 1$, then
\[
|L_{(x,0)}|=\lcm(|L_x|,|\alpha|).
\]
In this case, by \eqref{a}, we can choose $a\in\mathbb{Z}_p^n$ so that $(y,a)$ is a witness of a regular orbit.
\end{proof}

To conclude the proof, we use the main result of \cite{Horo}, namely that every automorphism of a finite nilpotent group has a regular orbit. We also use the embedding from Lemma \ref{around the center}(iv), which allows us to determine orbit lengths in the principal quandle by comparing their projections onto the original quandle and onto the quotient by the center of the displacement group, using Lemma \ref{direct product}.


\begin{theorem}\label{HC for nilpotent}
    Finite nilpotent connected quandles have a regular orbit.
\end{theorem}

\begin{proof}
Let $Q$ be a smallest finite connected nilpotent quandle with no regular orbit. By Proposition \ref{HC prime power}, we may assume that $Q$ has prime power order, say $p^n$, and, by Proposition \ref{HC equivalent}, that $Q$ is faithful. We can represent $Q$ as
\[
Q=\mathcal{Q}(G,H,f),
\]
where $G$ is a $p$-group and $H=Fix(f)$. Moreover, $|f|=|L_H|$, since $\mathcal{Q}(G,f)$ is a cover of $Q$ and therefore
\[
|L_1|=|f|=|L_H|
\]
(see Example \ref{basic ex}(iv) and Theorem \ref{lambda is strict}). Let $x_0$ be a witness of a regular orbit of $f$.

If $H=1$ (for instance, if $Q$ is simple or if $\dis(Q)$ is abelian), then
$Q\cong\mathcal{Q}(G,f)$. Hence, $f$ has a regular orbit by
\cite[Corollary 1]{Horo}.

Assume that $|H|>1$. By Lemma \ref{lemma on cycles}, we have
\[
|f|=|x_0^f|=|x_0H^{L_H}|\,p^s
\]
for some $s\in\mathbb{N}$. If $s=0$, then $x_0H$ is a witness of a regular orbit of $L_H$, and we are done. Thus, assume that $s>0$. By Lemma \ref{around the center}(iv), the quandle $\mathcal{Q}(G,f)$ embeds into
\[
Q\times\mathcal{Q}(G/Z(G),f_{Z(G)}).
\]
Therefore, by Lemma \ref{direct product},
\[
|f|=|x_0^f|
=\lcm\bigl\{|x_0H^{L_H}|,\,
|x_0Z(G)^{L_{Z(G)}}|\bigr\}
=|x_0H^{L_H}|\,p^s.
\]

We have
\[
v_p(|f|)
\geq v_p(|f_{Z(G)}|)
\geq v_p\bigl(|x_0Z(G)^{f_{Z(G)}}|\bigr)
=v_p(|f|).
\]
Therefore, all these quantities are equal, and hence
\[
v_p(|L_H|)=v_p(|f|)=v_p(|f_{Z(G)}|).
\]
Moreover, by Lemma \ref{around the center}(iii),
\[
|L_{[x]_{\zeta_Q}}|=|f_{Z(G)}|,
\]
so
\[
v_p(|L_{[x]_{\zeta_Q}}|)
=v_p(|f_{Z(G)}|)
=v_p(|L_H|)
\]
for every $x\in Q$.

%
%




Let $\alpha$ be a minimal central congruence. By the minimality of $Q$, the quotient $Q/\alpha$ has a regular orbit. We have a chain of group homomorphisms given by

\[
\lmlt(Q)\longrightarrow\lmlt(Q/\alpha)
\longrightarrow\lmlt(Q/\zeta_Q),
,\quad 
L_x\longmapsto L_{[x]_\alpha}
\longmapsto L_{[x]_{\zeta_Q}}.
\]
Therefore,
\[
v_p(|L_x|)
\geq v_p(|L_{[x]_\alpha}|)
\geq v_p(|L_{[x]_{\zeta_Q}}|).
\]
By the equality established above, all three quantities are equal. By Lemma \ref{minimal central}, $Q$ is a central extension of $Q/\alpha$, and the blocks of $\alpha$ are strictly simple quandles of prime power order. Moreover,
\[
v_p(|L_x|)=v_p(|L_{[x]_{\zeta_Q}}|).
\]
Hence, Proposition \ref{orbits for minimal 3} applies, and $Q$ has a regular orbit.
    \end{proof}

\section*{Declaration on the Use of AI}
The free version of ChatGPT (OpenAI) was used exclusively to assist with grammar checking and text proofreading, in order to improve the linguistic accuracy, clarity, and readability of the manuscript. All scientific content, interpretations, and conclusions were developed and reviewed by the author.

\bibliographystyle{amsalpha}
\bibliography{references_sorted_by_surname} 
\end{document}